\documentclass[journal]{IEEEtran}
\usepackage{amsmath,amssymb,amsthm}
\usepackage{graphicx}
\usepackage{booktabs}
\usepackage{cite}
\usepackage{url}
\usepackage{array}
\providecommand{\href}[2]{#2}
\newtheorem{theorem}{Theorem}
\newtheorem{proposition}[theorem]{Proposition}
\newtheorem{lemma}[theorem]{Lemma}
\newtheorem{corollary}[theorem]{Corollary}
\theoremstyle{definition}
\newtheorem{definition}[theorem]{Definition}
\newtheorem{example}[theorem]{Example}
\theoremstyle{remark}
\newtheorem{remark}[theorem]{Remark}

\begin{document}
\title{Explainable and Reproducible Heat Transfer Models for Stacked Memory with Decentralized Topology}
\author{Musung~Kang}
\maketitle

\begin{abstract}
Structure functions read the heat path of stacked memory from a measured step response.
A sink at a junction node maps each cumulative resistance $R$ of the Cauer ladder to $R/(1+dR)$ and scales its capacitance by $(1+dR)^2$.
The inverse map removes electrothermal feedback that follows the junction temperature, and at the loop gains $\pm 0.3$ it beats division by the measured power.
A die stack with laterally uniform layers is a layered product, with one tridiagonal problem per lateral mode.
A companion paper proves explainable rules for a decentralized topology of heat sources and heat paths, for the mean rise weighted by the heat.
Links follow the heat flow and sinks the temperature, so with every die dissipating links are sparse in the centre and dense at the cooled faces.
Memory of a fixed power belongs outside the region that the heat would make hottest.
This lowers the mean rise by $47$ percent in a cooled cube at half density and by $2$ to $4$ percent in HBM stacks.
Rearranging the vias of imec changes the predicted peak by about one percent, and with four floors golden ratio shifts are within $0.2$ percent of the best found.
The supplement names the scripts and data of every figure and table.
The predicted ranges contain the bonded wafer pairs of imec.
They miss ratios between test chips by up to $48$ percent, spot rises by up to $73$ percent and the gains of hybrid bonds by a factor of $3.5$ to $4.3$.
\end{abstract}


\section{Introduction}

Stacked memory has become very important in the era of AI and robotics.
Heat is one of its main engineering obstacles \cite{HY26,CLA26}.
Thermal transient testing reads the resistances and capacitances along the heat path of a package from a measured step response, through the structure function \cite{SV88,Sz98,JE10}.
Only a limited number of stages of a Cauer ladder can be identified from a measured step response \cite{SSG26}.

A sink at a junction node of one cell changes the Cauer ladder of the node in closed form.
This is the co-recursive relation of orthogonal polynomials at zero \cite{Ch57}, which the  companion paper \cite{KanA} proves together with the other results on the Cauer ladder that we use.
We read it as an exact map of structure functions.
Its inverse removes a known path at the junction, and the same map removes electrothermal feedback from heating curves recorded at a constant current, which compact electrothermal models also have to treat \cite{CDM03}.

A finite volume model of a die stack repeats a few patterns. Compact thermal models such as HotSpot \cite{HGV06} and 3D-ICE \cite{SVR10} use such grids.
A block of one material on a tensor grid is a Cartesian product of weighted paths, and a stack of dies with laterally uniform layers is a layered product whose conductances change from layer to layer.
Its conductance and capacity matrices are then sums of Kronecker products with three or more factors, and every port quantity reduces to one tridiagonal problem on the layers for each lateral mode.

Stacks also receive local heat paths under a budget, such as copper pads, through-silicon vias, better bonds and embedded channels.
Thermal via planning places vias by heuristics that follow the heat flow or the temperature \cite{CZ05,GS06,CLS11}. Topology optimization sizes conducting material with the same sensitivities \cite{BS04,GHBS06}, and constructal networks of conducting paths widen toward the heat sink \cite{Bej97}.
 The companion paper \cite{KanA} proves where such paths belong, and we test the rule on the via arrays of imec.

The paper offers five things.
\begin{enumerate}
\item Heat transfer in die stacks with laterally uniform layers as layered products, with one tridiagonal problem on the layers for each lateral mode (Section~\ref{sec:product}).
\item The exact map of structure functions and the correction of heating curves for electrothermal feedback, tested at strong feedback and at the loop gain of a copper heater (Sections~\ref{sec:map} and~\ref{sec:sim}).
\item A decentralized topology of heat sources and heat paths. Links follow the heat flow, sinks follow the temperature, and memory leaves the hottest region free. The companion paper \cite{KanA} proves these rules, and we test them on stacks and on the via arrays of imec (Sections~\ref{sec:design} and~\ref{sec:arrangements}).
\item Explainable results. Table~\ref{tab:sources} gives for each result the reason why it holds, its classical source and what is new.
\item Reproducible predictions. The predictions come before the comparisons, the comparisons keep their errors (Section~\ref{sec:measured}), and Section~\ref{S-sec:repro} of the supplement lists the scripts and data of every figure and table.

\end{enumerate}
We predict first and compare second, and a fitted parameter is named together with the data that fix it.
The test vehicles of imec are our main benchmark.
Table~\ref{tab:sources} lists the results with  the reasons why they hold and their classical sources.
 The companion paper \cite{KanA} proves the results on the Cauer ladder and the rules of placement that this paper uses, and this paper claims none of them as new.
The supplementary material holds the data of the models, the tensor formalism with its proofs, further simulations and the details of every comparison.

\begin{table*}[!t]
\centering
\scriptsize
\caption[Results, reasons and sources]{Results, the reasons why they hold, their classical sources and what is new here, as far as we know. The companion paper \cite{KanA} proves the results marked with it.}\label{tab:sources}
\begin{tabular}{p{2.3cm}p{5.2cm}p{4.5cm}p{4.2cm}}
\toprule
Result & Why it holds & Classical source & New here\\
\midrule
Proposition~\ref{prop:product} & the lateral factors commute with the whole network, so each lateral mode leaves one problem on the layers & separation of variables, Fourier series and quadrupoles for layers \cite{Ne36,MYC04,BMW14,MABDM00} & port measures with weights per layer on finite volume meshes\\
Proposition~\ref{prop:ladder} \cite{KanA} & a sink at the port changes only the first entry of the Jacobi matrix of the port & co-recursive polynomials at $0$ \cite{Ch57} & none\\
Proposition~\ref{prop:electrothermal} & power that grows with the junction temperature acts as a sink of conductance $-\kappa$ at the junction & the loop gain $Z/(1-\kappa Z)$ of feedback \cite{AM08} & the correction of heating curves by the inverse map, with its error\\
Theorem~\ref{thm:density} \cite{KanA} & a link gains the square of the temperature difference that it bridges, and a sink the square of the temperature that it touches & adjoint sensitivity \cite{DR69}, compliance in topology optimization \cite{BS04,GHBS06}, optimal conductances \cite{Duf68}, effective resistance and leader selection \cite{GBS06,GBS08,LFJ14} & none in substance\\
Lemma~\ref{lem:monotone}, Theorem~\ref{thm:centre} \cite{KanA} & with heat spread along an axis, each cell adds its heat to the flow toward the cooled ends & Kronecker sums \cite{LRT64}, inverse positive matrices \cite{BP94}, constructal conducting paths \cite{Bej97} & the monotone axial heat flow and the opposite rules for links and sinks\\
Theorem~\ref{thm:free} \cite{KanA} & a source pays the temperature of its cell, so the hottest cells stay empty, and an empty core floats at one temperature & rearrangements on a ball \cite{BM91}, the obstacle problem \cite{Caf98}, the gap of Frank and Wolfe \cite{FW56}, heat source layout and thermal floorplanning \cite{CWS16,ASY18,CWZ04} & the network form with sinks, with free components at one temperature away from the coolant\\
Sections~\ref{sec:arrangements} and~\ref{sec:measured} & predictions first, with inputs from the cited papers or stated ranges, and errors kept & none & predictions of published measurements with their errors\\
\bottomrule
\end{tabular}
\end{table*}

\section{Master equation and stacked dies}\label{sec:setting}

\subsection{The network and its structure function}

We model a package by a finite volume network of rectangular cells, as in the  companion paper \cite{KanA}.
Two cells $x$ and $y$ that share a face $f$ are joined by the conductance
\[
c_{xy}=\frac{|f|}{\delta_x/k_x+\delta_y/k_y},
\]
where $\delta_x$ and $\delta_y$ are the distances from their centres to the face and $k_x$ and $k_y$ are their conductivities.
A film coefficient joins a boundary cell to the coolant, which is one node at a fixed temperature.
Let $C$ be the diagonal matrix of heat capacities, $L$ the grounded Laplacian of these conductances and $q$ the heat rates.
The temperatures $T$ above the coolant then obey the master equation
\begin{equation}\label{eq:master}
C\dot T=-LT+q.
\end{equation}
A port is a vector $p\geq 0$ with $\mathbf 1^{\mathsf T}p=1$ that heats and reads with the same weights.
Its impedance $Z_p(s)=p^{\mathsf T}(L+sC)^{-1}p$ is a terminating Stieltjes continued fraction, whose stages form the Cauer ladder of the port with the capacitances $C_k$ and the conductances $g_k$ \cite{KanA}.
Its resistance is $R_p=Z_p(0)$, and its step response $h_p(t)$ is the rise of $p^{\mathsf T}T$ per watt after a step of heat in $p$.

\begin{definition}\label{def:structure}
The cumulative structure function of the port is the step function $\Phi_p(R)=C_\Sigma(k)$ for $R_\Sigma(k)\leq R<R_\Sigma(k+1)$ and $1\leq k\leq n$.
\end{definition}

\begin{figure*}[!t]
\centering
\includegraphics[width=\textwidth]{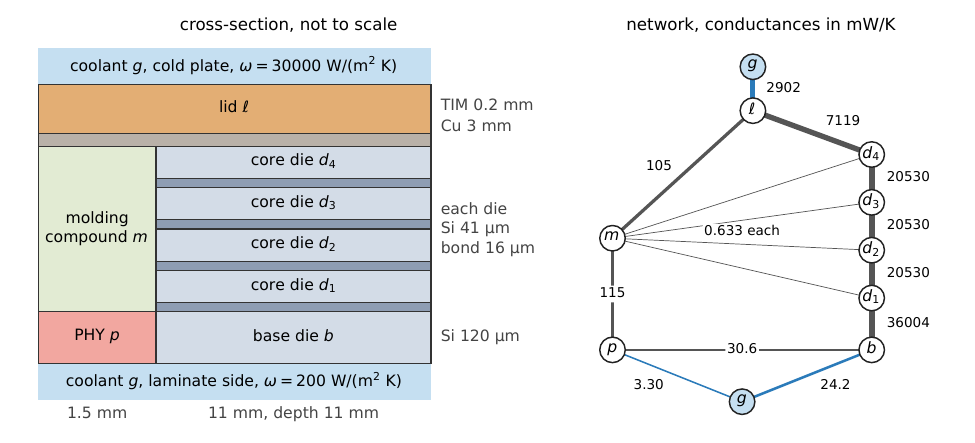}
\caption{A network that resembles a high bandwidth memory stack. On the left the cross-section with four core dies $d_1,\dots,d_4$, the PHY strip $p$ and the rest $b$ of the base die, molding compound $m$ and the lid $\ell$. On the right the network with its conductances. The coolant $g$ is one node, drawn twice.}\label{fig:hbm}
\end{figure*}

The exact results on the Cauer ladder concern a port of one cell, which models a lumped junction node.
In a fine mesh a single cell is a discretization object, whose capacitance shrinks and whose resistance grows under refinement, while ports spread over an area converge.
Our tests of the electrothermal correction therefore use a strip of cells.
Figure~\ref{fig:hbm} shows a cross-section of a memory stack and its network of eight cells, and Section~\ref{S-sec:data} of the supplement lists its capacities and conductances.

\subsection{Stacked dies as layered products}\label{sec:product}

\begin{definition}\label{def:product}
Let $(L_i,C_i)$ for $i=1,\dots,n$ and $(L_b,C_b)$ be networks on cell sets $V_1,\dots,V_n$ and $V_b$ as in Section~\ref{sec:setting}, except that each $L_i$ may have no sink and is then only positive semidefinite.
Let $\Theta_1,\dots,\Theta_n$ be nonnegative diagonal matrices on $V_b$ with the entries $\theta_{i,y}$, and let $c_0>0$ be a constant in J/K.
The layered product of these networks is the network on $V_1\times\dots\times V_n\times V_b$ with
\begin{align*}
L&=\frac{1}{c_0^{\,n}}\sum_{i=1}^n C_1\otimes\dots\otimes L_i\otimes\dots\otimes C_n\otimes C_b\Theta_i\\ &\quad+\frac{1}{c_0^{\,n}}\,C_1\otimes\dots\otimes C_n\otimes L_b,\\
C&=\frac{1}{c_0^{\,n}}\,C_1\otimes\dots\otimes C_n\otimes C_b,
\end{align*}
where the term $i$ of the sum has $L_i$ in the place $i$.
For $n=1$ and $\Theta_1=I$ it is the Cartesian product of two networks.
For $n=1$ and $\Theta_1=e_re_r^{\mathsf T}$ with a cell $r$ of $V_b$, the edges of $V_1$ join only the cells $(x,r)$, and a copy of $V_b$ hangs from each cell of $V_1$ at its root $r$.
This is a rooted product, and for $n=1$ the layered product is a weighted form of the generalized hierarchical product of Barri\`ere, Dalf\'o, Fiol and Mitjana \cite{BDFM09}.
\end{definition}

The weights $\theta_{i,y}$ and the number $n$ of lateral factors are unrelated to the factors $\theta_k$ and to the number of atoms in Section~\ref{sec:port}.

A stack of dies has $n=2$.
The factors $V_1$ and $V_2$ hold the columns of the footprint in the two lateral directions, and $V_b$ holds the layers from the bottom up.
The weights $\theta_{1,y}$ and $\theta_{2,y}$ scale the lateral conductances of the layer $y$ in the two directions, $L_b$ holds the conductances between the layers, and $C_b$ holds their capacities.
All of them may change from layer to layer, and a layer may conduct differently in the two lateral directions.
In the layered product an edge of $V_i$ in the layer $y$ has the conductance of $V_i$ multiplied by $\theta_{i,y}C_y$ and by the capacities of the cells in the other lateral factors, divided by $c_0^{\,n}$.
An edge of $V_b$ has its conductance multiplied by the capacities of the lateral cells and divided by $c_0^{\,n}$, and the sinks of the factors give sinks in the same way.
The matrix $L$ is positive definite, since $C^{-1/2}LC^{-1/2}$ is a sum of positive semidefinite matrices and one positive definite matrix by Proposition~\ref{prop:product}(i) below.

\begin{proposition}\label{prop:product}
Let $L$ and $C$ form a layered product, and let $p=p_1\otimes\dots\otimes p_n\otimes p_b$ for ports $p_i$ of $V_i$ and $p_b$ of $V_b$.
Let $S_i$, $\mu_i$ and $\gamma_i$ be the matrix $S$, the spectral measure and the number $\gamma$ of $p_i$ in $V_i$, and define $S_b$, $\mu_b$ and $\gamma_b$ in the same way.
Let $K_i$ and $K_b$ be the kernels of the factors.
\begin{enumerate}
\item[(i)] $S=\sum_iI\otimes\dots\otimes S_i\otimes\dots\otimes I\otimes\Theta_i+I\otimes\dots\otimes I\otimes S_b$, $\xi=\xi_1\otimes\dots\otimes\xi_n\otimes\xi_b$ and $\gamma=c_0^{\,n}\gamma_1\cdots\gamma_n\gamma_b$.
\item[(ii)] For $s\geq 0$ we have
\begin{gather*}
Z_p(s)=c_0^{\,n}\gamma_1\cdots\gamma_n\int Z^{\lambda}_b(s)\,d\mu_1(\lambda_1)\cdots d\mu_n(\lambda_n),\\ Z^{\lambda}_b(s)=p_b^{\mathsf T}\left(L_b+C_b\sum_i\lambda_i\Theta_i+sC_b\right)^{-1}p_b.
\end{gather*}
\item[(iii)] If $\Theta_i=I$ for every $i$, then $Z^\lambda_b(s)=Z_{p_b}(s+\lambda_1+\dots+\lambda_n)$, $\mu_p=\mu_1*\dots*\mu_n*\mu_b$ and $p^{\mathsf T}K(t)p=c_0^{\,n}\,(p_1^{\mathsf T}K_1(t)p_1)\cdots(p_n^{\mathsf T}K_n(t)p_n)\,(p_b^{\mathsf T}K_b(t)p_b)$.
\item[(iv)] If $\Theta_i=I$ for every $i$, then $\alpha_1$ is the sum of the means of $\mu_1,\dots,\mu_n$ and $\mu_b$, and the first stage of the Cauer ladder of $p$ has $C_1=\gamma^{-1}$ and $g_1=\alpha_1C_1$.
\end{enumerate}
\end{proposition}
The proof is in Section~\ref{S-sec:tensor} of the supplement, which also treats equal fins and bumps as rooted products.

Transfer matrices through the layers give the steady temperatures of periodic stacks.
A stack of $N$ equal slabs above a load without sinks rises by the resistance of one slab per watt for each added slab, up to terms that decay geometrically in $N$, as Proposition~\ref{S-prop:periodic} of the supplement shows.

\subsection{The map of structure functions}\label{sec:map}\label{sec:port}

A conductance $d$ from the port cell $u$ to the coolant changes the Cauer ladder of the port in closed form \cite{KanA}.

\begin{proposition}\label{prop:ladder}
Let $p$ be a port and $L'=L+d\,pp^{\mathsf T}$ with $\displaystyle d>-\frac{1}{R_p}$. For $p=e_u$ and $d>0$ this is a sink of conductance $d$ at $u$.
Put $\theta_k=1+dR_\Sigma(k)$ for $1\leq k\leq n+1$. The Cauer ladder of $p$ after the change has $n$ stages, with
\[
C'_k=\theta_k^2C_k,\qquad g'_k=\theta_k\theta_{k+1}g_k\qquad(1\leq k\leq n).
\]
Hence the stage at the cumulative resistance $R$ moves to $\displaystyle\frac{R}{1+dR}$, and its capacitance is multiplied by $(1+dR)^2$.
\end{proposition}
The proof is in \cite[Proposition~12]{KanA}.
In circuit terms $\displaystyle\frac{R}{1+dR}$ is $R$ in parallel with the resistance $\displaystyle\frac{1}{d}$.
The map is causal in $R$, since the new ladder up to $\displaystyle\frac{R}{1+dR}$ depends only on the old ladder up to $R$.
It therefore applies to the part of a measured structure function that can be identified \cite{SSG26}, and its inverse, with $-d$ in place of $d$, removes a known sink or resistive path $d$ at the port.
A path with heat capacity has an admittance $Y(s)$ that is not constant.
The map with $d=Y(0)$ then gives the right resistance of the port but not its stages.

A physical change of the form $d\,pp^{\mathsf T}$ arises when the power of a junction follows its temperature.

\begin{proposition}\label{prop:electrothermal}
Let the power released in a port $p$ follow the temperature that it reads, $q(t)=(P_0(t)+\kappa\,p^{\mathsf T}T(t))\,p$ with a constant $\kappa$ in W/K, and let $\kappa R_p<1$.
Then the response of $p^{\mathsf T}T$ to $P_0$ has the impedance $\displaystyle\frac{Z_p}{1-\kappa Z_p}$, and its Cauer ladder is the one of Proposition~\ref{prop:ladder} with $d=-\kappa$.
Conversely the passive ladder follows from the apparent one by Proposition~\ref{prop:ladder} with $d=\kappa$.
If $\kappa R_p\geq 1$, the matrix $L-\kappa pp^{\mathsf T}$ is not positive definite.
If the power is switched off at $t=0$ after a steady state, then $p^{\mathsf T}T(t)=P_s(R_p-h_p(t))$ for $t\geq 0$, where $P_s$ is the power just before the switch.
\end{proposition}
The proof is in Section~\ref{S-sec:tensor}.

At a constant heating current $I$ the power $IV$ follows the junction temperature through the calibrated temperature coefficient of the voltage, so $\displaystyle\kappa=I\frac{dV}{dT}$, which is negative for a forward-biased diode.
Heating through an on-resistance gives $\displaystyle\kappa=I^2\frac{dR_{\mathrm{on}}}{dT}>0$, and $\kappa R_p=1$ is the classical limit of thermal runaway.
Cooling curves divided by the measured power need no correction, while heating curves do, and Section~\ref{sec:practice} tests the correction on emulated measurements.
The proposition needs a junction that heats and reads with the same weights.
The heating curve is divided by the power $P_0$ at zero rise.
Divided by the final power $\displaystyle P_s=\frac{P_0}{1-\kappa R_p}$ instead, every resistance of the apparent ladder is multiplied by $1-\kappa R_p$ and every capacitance is divided by it,  and the passive ladder then follows from $\displaystyle R=\frac{\widetilde R}{1+\kappa(\widetilde R-R_p)}$ at each cumulative resistance $\widetilde R$ of this ladder. The capacitance of the stage there is multiplied by $\displaystyle\frac{(1+\kappa(\widetilde R-R_p))^2}{1-\kappa R_p}$, and the total resistance stays $R_p$.
The correction needs $\kappa$ from a calibration at the heating current, a sensor that is linear in the temperature over the rise, and a junction that heats and senses with the same weights.
This excludes heating through a distributed on-resistance.
A relative error $\varepsilon$ in $\kappa$ changes a corrected cumulative resistance $R$ by $-\varepsilon\kappa R^2$ to first order, which is at most $\varepsilon|\kappa|R_p$ relative to $R_p$.
The capacitance of the stage there changes by the factor $1+2\varepsilon\kappa R$.
 For $|\kappa R_p|=0.3$ and $\varepsilon=0.1$ the resistance at the end of the ladder moves by $3$ percent of $R_p$ and the capacitance there by $6$ percent. At a fixed capacitance the curve then moves by $3.4$ to $3.8$ percent of $R_p$.

\subsection{Density of local heat paths}\label{sec:design}

We call a layout decentralized when its heat sources and links lie away from the thermal centre, where the heat would collect, while its sinks reach into it.
The rules below make this precise for the mean rise weighted by the heat, and the companion paper \cite{KanA} proves them.
They do not cover the peak rise, and a concentrated load draws links next to it.

Local heat paths are added to a stack under a budget.
A link adds the conductance $a_e\geq 0$ to an edge $e$, as a copper pad, a through-silicon via or a better bond does.
A sink adds the conductance $s_x\geq 0$ from a cell $x$ to the coolant, as an embedded channel does.
With the costs $c_e>0$ and $d_x>0$ the budget is $\sum_ec_ea_e+\sum_xd_xs_x=\beta$.
The load $q\geq 0$ may be known or random, with the second moment $\Gamma=\mathbb E\,qq^{\mathsf T}$, and we measure an allocation by
\begin{equation}\label{eq:RGamma}
R_\Gamma=\mathbb E\,q^{\mathsf T}T=\operatorname{tr}\left(\Gamma L^{-1}\right),\qquad T=L^{-1}q.
\end{equation}
For a known load with $\mathbf 1^{\mathsf T}q=1$ this is the mean rise weighted by the heat, in K/W.
For $\Gamma=I$ it is the sum of the resistances from the cells to the coolant, the problem that Ghosh, Boyd and Saberi posed for one node of a graph \cite[Section~VII]{GBS06}.

\begin{theorem}\label{thm:density}
Let the edge $e$ join the cells $x$ and $y$.
\begin{enumerate}
\item[(i)] $R_\Gamma$ is a convex function of the added conductances, with $\displaystyle\frac{\partial R_\Gamma}{\partial a_e}=-\mathbb E\,(T_x-T_y)^2$ and $\displaystyle\frac{\partial R_\Gamma}{\partial s_x}=-\mathbb E\,T_x^2$.
\item[(ii)] An allocation is optimal if and only if there is $\lambda\geq 0$ with $\mathbb E\,(T_x-T_y)^2\leq\lambda c_e$ for every candidate edge and $\mathbb E\,T_x^2\leq\lambda d_x$ for every candidate cell, with equality wherever $a_e>0$ or $s_x>0$.
For a known load an optimal link has the conductance $\displaystyle g_e=\max\left(g^0_e,\frac{|F_e|}{\sqrt{\lambda c_e}}\right)$, where $F_e$ is its heat flow and $g^0_e$ its conductance without the link.
\item[(iii)] Let $\mu$ be the largest of the ratios $\displaystyle\frac{\mathbb E\,(T_x-T_y)^2}{c_e}$ and $\displaystyle\frac{\mathbb E\,T_x^2}{d_x}$ over the candidates. Every allocation satisfies
\[
R_\Gamma-R^\star_\Gamma\leq\beta\mu-\sum_ea_e\,\mathbb E\,(T_x-T_y)^2-\sum_xs_x\,\mathbb E\,T_x^2,
\]
where $R^\star_\Gamma$ is the optimal value.
\end{enumerate}
\end{theorem}
 The proof is \cite[Theorem~25]{KanA}.
Links therefore follow the heat flow, and sinks follow the temperature.
Part (i) is the adjoint sensitivity of circuit theory \cite{DR69}, and for a probe $q^*$ other than the load the derivative of $q^{*\mathsf T}T$ is $-(T_x-T_y)(T^*_x-T^*_y)$.
Duffin showed that optimal branch conductances with a fixed total are proportional to their currents \cite{Duf68}, the network form of the constant temperature gradient of the lightest cooling fin \cite{Duf59}.
Parts (ii) and (iii) carry the optimality conditions and the duality gap of Ghosh, Boyd and Saberi \cite{GBS06,GBS08} to a grounded network with a fixed background and random loads.
 The bound (iii), the gap of Frank and Wolfe \cite{FW56}, needs one solve and tells how far a layout is from the optimum. Section~\ref{S-sec:bondextra} applies part (i) to better bonds in a twelve-high stack.

Where the heat flow is largest depends on the load.
Along an axis on which the heat is spread, it grows toward the cooled faces.

\begin{lemma}\label{lem:monotone}
Let $L$ and $C$ form a layered product, and let the lateral factor $V_i$ be a path with sinks only at its two ends.
Let the heat be uniform per volume along $V_i$, that is, $q$ is $C_i\mathbf 1$ in the factor $V_i$ times a nonnegative vector on the other factors.
Then on every line of $V_i$ the heat flow of $V_i$ from the position $j$ to the position $j+1$ does not decrease with $j$.
\end{lemma}

The heat flow along such a line thus changes sign once, at the thermal centre of the line, and grows in size toward both ends.

\begin{theorem}\label{thm:centre}
Raise the conductance of the factor $V_i$ of Lemma~\ref{lem:monotone} between the positions $j$ and $j+1$ by $a_j\geq 0$ on all lines, with equal costs and equal conductances before the change.
\begin{enumerate}
\item[(i)] If the network and the load are symmetric under the reversal of $V_i$, an optimal allocation is symmetric, and its $a_j$ do not decrease with the distance from the middle.
\item[(ii)] If only the last end of $V_i$ is cooled, the $a_j$ of every optimal allocation do not decrease with $j$.
\item[(iii)] Let the layers and the load of a stack not depend on the lateral position, with insulated sides and links at the interfaces between layers.
For every load $q\geq 0$ and every cooling of the two faces, the optimal $a_j$ do not increase up to some interface and do not decrease after it.
The optimal sinks fill an interval of layers on which the temperature is largest and constant, and a layer of the interval between two others of it carries the sink $\displaystyle\frac{q_y}{T_{\max}}$.
 A lateral grading of the links or the sinks with the same totals per layer is never better, and it is worse unless it changes only links between layers of equal temperature.
\end{enumerate}
\end{theorem}

 The proofs are \cite[Lemma~26 and Theorem~27]{KanA}, where part (iii) follows from parts (iii) and (iv), since an optimal allocation may then be taken laterally uniform and the stack becomes a path of layers.
Theorem~\ref{thm:centre} makes precise the rule that heat paths should be sparse in the centre and dense at the surface.
The rule holds for links when the heat is spread along the direction of the flow and leaves through the faces.
Sinks follow the opposite rule, since they follow the temperature, which is largest at the thermal centre.
Cong, Luo and Shi sized thermal vias in proportion to the power above them \cite{CLS11}, a rule of the same kind for a stack cooled from one face.
A concentrated load breaks the hypothesis of Lemma~\ref{lem:monotone}, and the optimal links then gather next to it, as Section~\ref{sec:arrangements} shows.
Section~\ref{S-sec:densitychecks} gives further limits for random loads and for the peak rise. Section~\ref{S-sec:strong} checks the free space on strong products, where each cell meets all $26$ neighbours.

The same formulation tells where the memory itself should sit.

\begin{theorem}\label{thm:free}
Let a layout $q$ of memory have the total power $Q$, with $0\leq q_x\leq u_x$ in every cell, and the heat-weighted mean rise $\displaystyle R=\frac{q^{\mathsf T}L^{-1}q}{Q}$.
\begin{enumerate}
\item[(i)] $R$ is strictly convex in $q$, so the optimal layout is unique and has every symmetry of the network and of the capacities $u$.
\item[(ii)] A layout is optimal if and only if there is $\tau$ such that, with $T=L^{-1}q$, every cell with $T_x<\tau$ is full and every cell with $T_x>\tau$ is empty.
\item[(iii)]  Let $E$ be a connected component of the cells without memory at the optimum, and let $E$ contain a cell with $u_x>0$. Then $T=\tau$ on $E$, and no cell of $E$ is joined to the coolant.
\item[(iv)] Every layout satisfies $\displaystyle R-R^\star\leq\frac{2}{Q}\left(q^{\mathsf T}T-\min_{q'}q'^{\mathsf T}T\right)$, where $q'$ runs over the layouts of the power $Q$ and the minimum fills the coolest cells first.
\end{enumerate}
\end{theorem}

 The proof is \cite[Theorem~28]{KanA}.
The free space of the optimal layout is the region that the heat would make hottest.
It floats at one temperature, it is enclosed by memory at that temperature, and it stays away from the cooled faces.
 In a body cooled on all faces, or in a stack cooled at both ends, the optimum is symmetric, and in the slab and the ball of \cite[Example~29]{KanA} and the cube of Figure~\ref{fig:free} the free space lies in the centre.
Heuristic layouts of heat sources fill the coolest place first \cite{CWS16}, and convex relaxations of the layout problem are known \cite{ASY18}.
In the continuum Burton and McLeod showed that on a ball the energy is least for the radially increasing rearrangement of the load, which leaves the centre empty \cite{BM91}.
The free space is then the contact set of an obstacle problem \cite{Caf98}.
Theorem~\ref{thm:free} gives the exact form of the optimum in a network with sinks.

\section{Simulations with emulated measurements}\label{sec:sim}\label{sec:practice}\label{sec:application}

\subsection{Models and the emulated measurement chain}

We use two finite volume models of a high bandwidth memory stack, whose data Section~\ref{S-sec:data} gives.
The first is three-dimensional, with $68200$ cells, twelve core dies of $11$ mm by $11$ mm on a base die and a strip of the base die of width $1.5$ mm that holds the PHY.
The second is a cross-section through four core dies with $196$ cells of depth $11$ mm, which we refine by $m$ in both directions.
The strip $p$ of its PHY cells, weighted by volume, is the port of the electrothermal tests, and its middle cell $u$ is the port of the tests with a sink.

The emulated measurement samples the heating curve from $10\,\mu$s on a logarithmic grid with $40$ points per decade, with Gaussian noise of $0$, $0.02$ and $0.1$ percent of its final value.
A nonnegative fit of time constants on $50$ points per decade, regularized by the discrepancy principle, gives a Foster network, which we turn into a Cauer ladder \cite{Sz98}.
The time constants run from $10^{-2}t_0$ to $10\,t_1$, where $t_0$ and $t_1$ are the first and the last sample, and without noise the discrepancy principle uses a floor of $10^{-9}$ of the largest value of the curve.
We compare the resistances at $25$ capacitances from $4\cdot 10^{-3}$ to $0.3$ J/K at which neither curve has ended, relative to $R_p$, and report medians over the noise samples. Section~\ref{S-sec:junction} of the supplement checks Proposition~\ref{prop:ladder} on three changes at the PHY.

\subsection{Electrothermal correction}

We tested the correction on the strip $p$ of the grid refined by $m=3$, where $R_p=5.214$ K/W, with $\kappa R_p=0.3$ and $-0.3$.
The apparent resistances are $7.448$ and $4.011$ K/W, and Proposition~\ref{prop:ladder} maps the exact ladders to each other within relative rounding errors below $10^{-11}$.
Without correction the largest error is $22$ percent for the negative gain and $42$ to $45$ percent for the positive gain.
After the correction with $d=\kappa$ it is $4.3$ to $4.4$ percent without noise and $6$ to $12$ percent with noise, and the median error over the capacitances is $0.5$ to $1.9$ percent.
A passive measurement through the same chain has the same errors, so the correction removes the effect of the feedback and leaves that of the chain.
The feedback in these tests is strong.

 At the loop gains $\pm 0.06$ of Table~\ref{tab:et} the largest error without correction lies $4.1$ and $2.4$ percent of $R_p$ above that of the passive measurement, and the corrected curves lie within $0.2$ percent of it.
At such gains the correction is comparable to the error of the measurement chain.

Table~\ref{tab:et} adds the signed median error and three departures from the assumptions of Proposition~\ref{prop:electrothermal}, with the noise of $0.02$ percent.
Without correction the signed error is $+36$ and $-20$ percent of $R_p$ at the gains $0.3$ and $-0.3$, and after the correction it stays within $0.3$ percent, as for the passive measurement.
An error of $10$ percent in $\kappa$ leaves a signed error of $2.4$ to $2.8$ percent at these gains, and a loop gain that changes by $10$ percent over the rise leaves $2.2$ to $2.6$ percent.
Dividing the heating curve by the measured power $P(t)$ at each time, as is common, keeps the total resistance but distorts the curve.
Its largest errors are $11.0$ and $16.1$ percent at the gains $0.3$ and $-0.3$, against $8.3$ and $8.1$ percent after the correction.
All of these tests stay within the linear model of the network, and a measured heating curve with known feedback remains to be tested.

The test chips of imec in Section~\ref{sec:arrangements} heat with a copper meander at a constant current.
 Such a heater can read its own mean temperature, and we let its power follow this mean with $\kappa=\alpha P_0$, a feedback of rank one at the heater, where $\alpha=0.0039$ per K is the temperature coefficient of copper.
At the $120$ mW of the via study of imec \cite{OCV11} the loop gain is $0.051$ to $0.055$.
We emulated this heater in the model of Section~\ref{sec:arrangements}, sampled from $1\,\mu$s with $40$ points per decade and noise of $0.02$ percent. The reference ladder comes from $400$ Lanczos steps, which hold $98.5$ percent of the heater resistance.
Without correction the largest error of the structure function is $5.2$ to $5.7$ percent of the heater resistance, and after the correction it is $0.10$ percent, as for a passive measurement.
This held without vias, with the dense array and with its sunflower arrangement.
The heater lies on the back end of line, so its resistance, $108$ to $117$ K/W at the middle inputs, exceeds the readings of the diodes in the silicon below.
A meander dissipates locally, so its true feedback is spread over its cells and adds the covariance term of Proposition~\ref{S-prop:spread}, which we did not emulate.
A diode beside the heater reads a transfer impedance instead, which has no Cauer ladder.
At this small loop gain, division by the measured power does about as well, as Table~\ref{tab:et} shows at the gains $\pm 0.06$.

\begin{table*}[!t]
\centering
\footnotesize
\caption{Largest error of the structure function and, in parentheses, its signed median error over the capacitances, both in percent of $R_p$. The measurements of the strip are emulated with noise of $0.02$ percent, and the values are medians over six noise samples.}\label{tab:et}
\begin{tabular}{lcccc}
\toprule
Loop gain $\kappa R_p$ & $0.3$ & $-0.3$ & $0.06$ & $-0.06$\\
\midrule
Without correction & $44.3$ ($+35.9$) & $21.6$ ($-20.4$) & $12.1$ ($+5.3$) & $10.4$ ($-5.0$)\\
Corrected & $8.3$ ($-0.2$) & $8.1$ ($-0.3$) & $8.1$ ($-0.2$) & $7.8$ ($-0.2$)\\
Passive measurement & $8.0$ ($-0.2$) & $8.0$ ($-0.2$) & $8.0$ ($-0.2$) & $8.0$ ($-0.2$)\\
Corrected, $\kappa$ $10$ percent low & $9.4$ ($+2.5$) & $7.2$ ($-2.8$) & $8.3$ ($+0.3$) & $7.6$ ($-0.7$)\\
Corrected, $\kappa$ $10$ percent high & $8.3$ ($-2.6$) & $10.7$ ($+2.4$) & $7.9$ ($-0.7$) & $8.0$ ($+0.3$)\\
Corrected, $\kappa$ $20$ percent low & $13.5$ ($+5.2$) & $8.6$ ($-5.2$) & $8.3$ ($+0.9$) & $7.5$ ($-1.3$)\\
Corrected, $\kappa$ $20$ percent high & $10.3$ ($-5.1$) & $12.2$ ($+5.1$) & $7.8$ ($-1.2$) & $8.2$ ($+0.9$)\\
Loop gain rising by $10$ percent, corrected & $9.0$ ($+2.2$) & $7.6$ ($-2.6$) & $8.1$ ($+0.2$) & $7.7$ ($-0.7$)\\
Loop gain falling by $10$ percent, corrected & $9.3$ ($-2.2$) & $8.1$ ($+2.2$) & $8.0$ ($-0.7$) & $7.7$ ($+0.2$)\\
Divided by the measured power $P(t)$ & $11.0$ ($-2.5$) & $16.1$ ($+1.0$) & $7.1$ ($-0.6$) & $8.7$ ($-0.0$)\\
\bottomrule
\end{tabular}
\end{table*}

\subsection{Arrangements and density of heat paths}\label{sec:arrangements}

We tested Section~\ref{sec:design} on the test vehicle of imec with arrays of through-silicon vias \cite{OCT10,OCT11,OCV11}.
A die of $25\,\mu$m is bonded with Cu-Cu bonds and a polymer to a wafer of $725\,\mu$m.
A heater of $100\,\mu$m lies above no vias or above $7\times 7$ or $11\times 11$ vias of $5\,\mu$m at the pitches of $20$ and $13\,\mu$m.
A finite volume model of $68600$ cells predicts the peak first, with the inputs of Table~\ref{S-tab:inputs} and no fitted parameter.
The predicted peaks are $63.7$ to $81.0$, $52.5$ to $78.1$ and $46.9$ to $74.9$ K/W, against the $83.5$, $89$ and $73.5$ K/W read from the measured curves of \cite{OCV11}.
The dense array lies inside its range, and its predicted ratio $0.74$ to $0.92$ to the case without vias contains the measured $0.88$.
The case without vias lies $3$ percent above its range.
The sparse array raised the measured peak, which no model with uniform bonds gives, and the first model of the authors missed it too \cite{OCV11}.
Rearranging the $121$ vias in a staggered, a sunflower or a random pattern changes the predicted peak by at most $1.1$ percent.
Their pitch lies far below the length $\ell=\sqrt{ktR''}\approx 110\,\mu$m over which a die of thickness $t$ spreads heat above a bond of resistance $R''$ per area, so only their area fraction matters. Homogenized models of thermal vias rest on the same fact \cite{GS06}, and clustered arrays change the mean rise even less \cite{Hou16}.

Four tiers of this die, each above a bond with islands of $160\,\mu$m at a pitch of $400\,\mu$m, show the effect of the arrangement from floor to floor in Figure~\ref{S-fig:arrangements}.
Aligned Cu-Cu islands form columns and give the lowest rises, by at most $1.1$ percent.
 For embedded sinks the golden shift moves the lattice of the floor $q$ by the fractional part of $q\phi$ of the pitch along the diagonal of the cell. It lowers the mean rise by $1.5$ percent, while a random arrangement raises the peak by $22$ percent.
Section~\ref{S-sec:arrangements} sweeps the pitch $p$ from $0.25\,\ell$ to $8\ell$ under uniform heat. Up to $p=\ell$ every arrangement of links or sinks lies within $0.6$ percent of the aligned one. At $p=8\ell$ aligned links remain best, by up to $0.4$ percent. For sinks the golden shift gives the lowest heat-weighted rise of these arrangements, $9.0$ percent below aligned sinks, against $7.7$ for staggered and $4.0$ for random ones. Evenly smeared sinks, the bound from convexity, lie $15.3$ percent below.  Section~\ref{S-sec:arrangements} shows that it comes within $0.2$ percent of the best shifts that a direct search finds, while quadrant and staggered floors give lower peaks.

Eight tiers test Theorem~\ref{thm:centre}, in Figure~\ref{S-fig:arrangements}(f) and (g) and Table~\ref{S-tab:density}.
Every die dissipates the same power, the chuck cools the wafer, and a heat sink of $3\cdot 10^4$ W/(m$^2$K) may cool the top.
The budget is an area fraction of islands of $0.16$ per floor on average.
With the heat sink the optimal links fill the bonds $1$, $2$, $7$ and $8$ and leave the middle empty, and with the chuck alone they fall from the wafer upward.
 The optimal sinks fill an interval of floors, with equal fractions on the floors inside it, as Theorem~\ref{thm:centre}(iii) states, and with two cooled faces they leave the floors at the faces empty.
These are the allocations of Theorem~\ref{thm:centre}(iii), and islands with the same counts per floor keep the order of the profiles.
A lateral grading of the links changes the heat-weighted rise by less than $0.03$ percent, and a lateral grading of the sinks raises it by $3$ to $10$ percent.
A spot of $200\,\mu$m in the die $5$ reverses the rule, and the optimal links then fill the two bonds next to it.
Under uniform heat the  gains of the best layouts over uniform ones are a few percent, since the bonds hold only a part of the resistance, while sinks in the wrong floors cost up to $34$ percent.

\begin{figure*}[!t]
\centering
\includegraphics[width=0.95\textwidth]{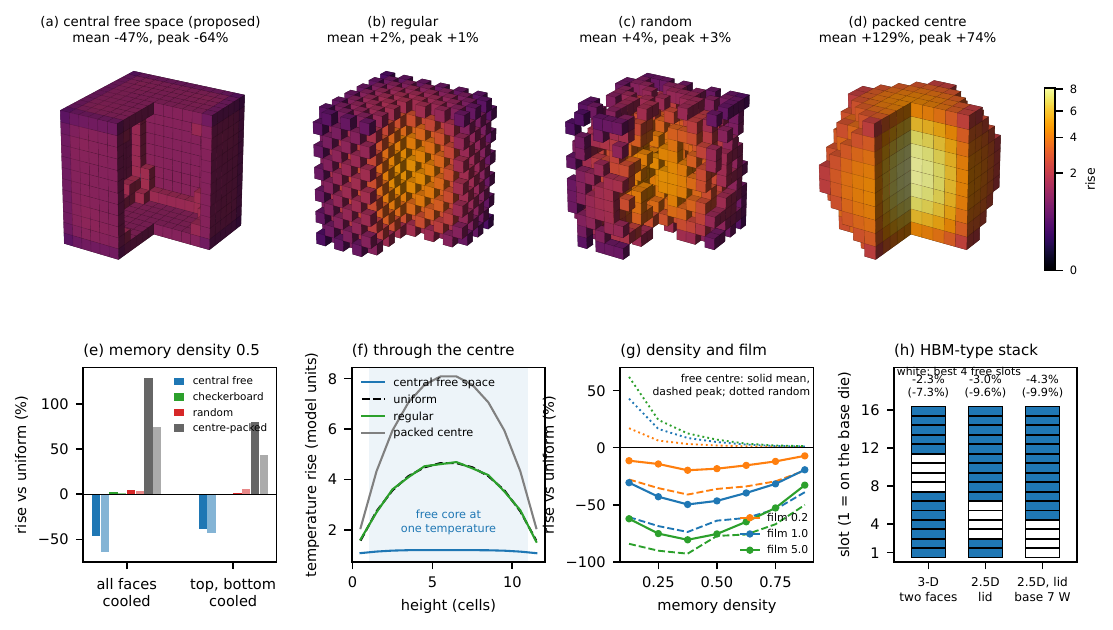}
\caption{Central free space at the same memory density. (a) to (d) A cube of $12^3$ cells cooled on all six faces, with half of its cells holding memory, seen from above and the side with a quarter cut away. The titles give the change of the heat-weighted mean and the peak rise against a uniform layout of the same power. Free cells are not drawn, and the colour gives the temperature. (e) The same changes, dark for the mean and pale for the peak, for cooling on all faces and on the top and bottom only. (f) Temperature on the vertical line through the centre, with the free core shaded. (g) Change of the mean (solid) and peak (dashed) rise of the central free space against the density of memory for three films, with random layouts dotted. (h) Best four free slots, in white, of a stack of sixteen slots with twelve active dies for three coolings. The numbers give the change of the mean rise against a uniform layout and, in parentheses, against the worst choice.}\label{fig:free}
\end{figure*}

Figure~\ref{fig:free} tests Theorem~\ref{thm:free} on a cube of $12^3$ cells of unit conductance, cooled on all six faces through a film equal to one cell conductance, with half of the cells holding memory. At the fractional optimum every empty cell lies at the threshold temperature within $2\cdot 10^{-15}$ relative, every full cell lies below it, and no empty cell touches a cooled face. Rounded to whole cells, the central free space lowers the heat-weighted mean rise by $47$ percent and the peak by $64$ percent against a uniform layout of the same power, with the density $0.5$ in every cell. A regular checkerboard and random layouts come out $2$ and $4$ percent worse than the uniform one, and  filling the cells farthest from the faces first raises the mean rise by $129$ percent. Over the densities from $0.125$ to $0.875$ the gain of the mean rise is $7$ to $20$ percent at a film of $0.2$, $19$ to $50$ percent at $1$ and $33$ to $81$ percent at $5$. The heat of a source crosses every layer between it and the coolant, so the cells far from every face are the most expensive places for heat, and the optimum leaves exactly these free. The free core then carries no heat, since its temperature is constant, and every memory cell keeps a short path to a face. Regular and random layouts keep sources in the core and only add local spots to the dome of the uniform layout. In a stack of $16$ slots with $12$ active dies of the HBM type, the best four free slots of all $1820$ choices lie in the middle when both faces are cooled. Under a lid with a weak path below they move toward the base die, and with $7$ W in the base die they sit right above it. There the gains are $2.3$, $3.0$ and $4.3$ percent of the mean rise against a uniform layout and up to $10$ percent against the worst choice, since the lid and the interface hold most of the resistance. Here the mean rise is that of the memory weighted by its heat, and it includes the rise from the base die. We enumerated all choices, since with a fixed background load the threshold of Theorem~\ref{thm:free} applies to $T+T_b/2$, where $T_b$ is the rise from the background.

Two limits apply to the central free space. The cube and the stacks are symmetric and uniform at the scale of the cells, while a real memory cell is grounded through its own die, its joints and its distances to the lid and the base die. The macro models do not resolve this asymmetric grounding at the level of the cells, so the gains in a package may be smaller. A free centre also has to be built. It needs mechanical support, routing of signals and power around it, and dummy silicon, spacers or an embedded channel when it is cooled, and we did not study these obstacles.

\section{Predictions against published measurements}\label{sec:measured}

\begin{figure*}[!t]
\centering
\includegraphics[width=0.9\textwidth]{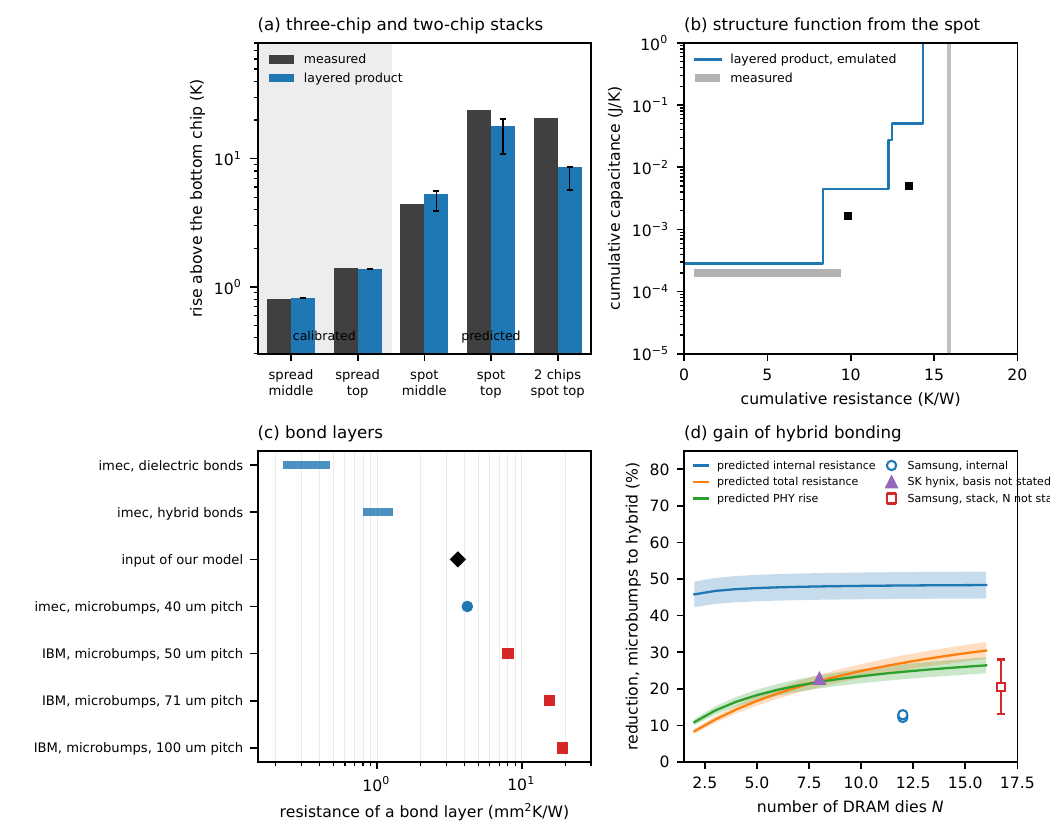}
\caption{Predictions against measurements on die stacks. (a) Rises of the three-chip and two-chip stacks of \cite{MIS11,MIS12}, measured and from the layered product. The shaded values calibrate one conductivity, and the others are predicted. The error bars cover the unknown position of the sensor. (b) Structure function from the spot, the measured features read from \cite{MIS12} and the emulated measurement of the layered product with the film of the authors' model. The grey bar marks the measured plateau, the squares the measured step near $9.8$ K/W and the value at $13.5$ K/W, and the band the measured divergence. (c) Resistances of bonding layers measured by imec and IBM \cite{OCW20,CVL20,CAD12}, and the input of our model. (d) Reduction from microbumps to hybrid bonds against the number of dies, predicted with the interfaces of imec  and measured \cite{PNH26,KLK23}, with the value that SK hynix reported without stating its basis \cite{KLJ23}. The stack reductions of Samsung, whose number of dies is not stated, are drawn at the right edge.}\label{fig:hw}
\end{figure*}

We use the theory first and the measurements second.
The inputs of each prediction come from the cited paper or from independent measurements, and no input is tuned to the value that it predicts.
Where a paper leaves an input open, we carry its range.
We keep three errors apart, namely the error of the theory itself, the error from inputs that the papers leave open, and the error of the measurement or of reading a published figure.
A fitted parameter is named together with the data that fix it, and only the other data count as predictions.
The test vehicles of imec, whose layers are documented in detail, are our main benchmark. The column Kind of Table~\ref{tab:hw} says what each row tests.
Table~\ref{tab:hw} and Figure~\ref{fig:hw} collect the comparisons, and the errors stay as they are.
Section~\ref{S-sec:measuredextra} of the supplement gives every comparison in detail, and Table~\ref{S-tab:inputs} there lists the inputs.

\begin{table*}[!t]
\centering
\footnotesize
\caption[Predictions against measurements]{Predictions of the theory against measurements on die stacks. The inputs come from the cited papers, from imec or from stated ranges of composition, and Table~\ref{S-tab:inputs} of the supplement lists them.  The conductivity of the interconnect layer is calibrated on the spread load of each stack of \cite{MIS11,MIS12}, and no other parameter is fitted. The rows of the vias use the polymer bond of the via study with copper pads at the vias. Ranges cover inputs that the papers leave open. The error is the predicted minus the measured value, relative to the measured one, from unrounded values. The column Kind says what a row tests. A spread row is a prediction that depends on lateral spreading, and a check is an identity of a layered product. The row marked cal. comes from the data that fix the conductivity, so it is not a prediction. An inputs row tests joint resistances from other test vehicles through a one-dimensional series. The diodes of imec are read at the centre of the heater.}\label{tab:hw}
\begin{tabular}{p{4.6cm}ccccc}
\toprule
Quantity & Kind & Predicted & Measured & Error & Source\\
\midrule
Wafer pair, $1.3\,\mu$m bond, $50\,\mu$m top silicon (K/W) & spread & $30$ to $43$ & $38.5\pm 1.8$ & inside & \cite{OCH16}\\
Wafer pair, $1.3\,\mu$m bond, $5\,\mu$m top silicon (K/W) & spread & $47$ to $67$ & $49.2\pm 4.2$ & inside & \cite{OCW20}\\
Wafer pair, $550$ nm bond, $5\,\mu$m top silicon (K/W) & spread & $25$ to $34$ & $28.3\pm 2.8$ & inside & \cite{OCW20}\\
Ratio of the second to the first & spread & $1.53$ to $1.61$ & $1.28$ & $20$ to $26$\% & \cite{OCH16,OCW20}\\
Ratio of the third to the second & spread & $0.47$ to $0.55$ & $0.58$ & $-19$ to $-5$\% & \cite{OCW20}\\
Single die, heater of $100\,\mu$m, peak (K/W) & spread & $37.8$ to $43.8$ & $34$ & $11$ to $29$\% & \cite{OCT10}\\
Single die, heater of $50\,\mu$m, peak (K/W) & spread & $74.7$ to $83.4$ & $60$ & $25$ to $39$\% & \cite{OCT10}\\
Thinned die, heater of $100\,\mu$m, peak (K/W) & spread & $48.9$ to $78.8$ & $82$ & $-40$ to $-4$\% & \cite{OCT11}\\
Thinned die, heater of $50\,\mu$m, peak (K/W) & spread & $89.4$ to $124.9$ & $125$ & $-28$ to $0$\% & \cite{OCT11}\\
Thinned over single, heater of $100\,\mu$m & spread & $1.26$ to $1.89$ & $2.41$ & $-48$ to $-21$\% & \cite{OCT10,OCT11}\\
Thinned over single, heater of $50\,\mu$m & spread & $1.18$ to $1.53$ & $2.08$ & $-43$ to $-26$\% & \cite{OCT10,OCT11}\\
Vias under a heater of $100\,\mu$m, none (K/W) & spread & $63.7$ to $81.0$ & $83.5$ & $-24$ to $-3$\% & \cite{OCV11}\\
Vias, $7\times 7$ (K/W) & spread & $52.5$ to $78.1$ & $89$ & $-41$ to $-12$\% & \cite{OCV11}\\
Vias, $11\times 11$ (K/W) & spread & $46.9$ to $74.9$ & $73.5$ & inside & \cite{OCV11}\\
Ratio of $11\times 11$ to none & spread & $0.74$ to $0.92$ & $0.88$ & inside & \cite{OCV11}\\
Layer ratio, lower chip powered, $50$ and $71\,\mu$m pitch & check & $1$ & $0.95$ to $1.04$ & $-4$ to $5$\% & \cite{CAD12}\\
The same at $100\,\mu$m pitch & check & $1$ & $0.76$ to $0.89$ & $12$ to $32$\% & \cite{CAD12}\\
Three chips, spread $3$ W, middle over top & cal. & $0.58$ to $0.62$ & $0.57$ & $2$ to $9$\% & \cite{MIS11}\\
Three chips, spot $2$ W, middle (K) & spread & $3.9$ to $5.6$ & $4.4$ & $-11$ to $27$\% & \cite{MIS11}\\
Three chips, spot $2$ W, top (K) & spread & $10.9$ to $20.6$ & $24.0$ & $-55$ to $-14$\% & \cite{MIS11}\\
Two chips, spot $2$ W, top (K) & spread & $5.7$ to $8.6$ & $20.8$ & $-73$ to $-59$\% & \cite{MIS12}\\
Structure function, plateau (J/K) & spread & $2.84\cdot 10^{-4}$ & $2\cdot 10^{-4}$ & $42$\% & \cite{MIS12}\\
Structure function, end of the plateau (K/W) & spread & $8.3$ & $9.4$ & $-12$\% & \cite{MIS12}\\
Structure function at $9.85$ K/W (J/K) & spread & $4.5\cdot 10^{-3}$ & $1.65\cdot 10^{-3}$ & $2.7$ times & \cite{MIS12}\\
Structure function at $13.5$ K/W (J/K) & spread & $5.0\cdot 10^{-2}$ & $5\cdot 10^{-3}$ & $10$ times & \cite{MIS12}\\
Structure function, divergence (K/W) & spread & $14.4$ & $15.8$ to $16$ & $-10$ to $-9$\% & \cite{MIS12}\\
Hybrid bonds, twelve dies, drop of internal resistance (\%) & inputs & $44.6$ to $51.9$ & $12.2$ to $12.9$ & $3.5$ to $4.3$ times & \cite{PNH26}\\
Hybrid bonds, drop of stack resistance (\%) & inputs & $20$ to $33$ & $13$ to $28$ & ranges overlap & \cite{KLK23}\\
Resistance added per die (K/W) & inputs & $0.069$ & $0.19$ & $0.36$ times & \cite{SOH16}\\
Share of the joints (\%) & inputs & $60$ & at least $40$ & consistent & \cite{KLK22}\\
\bottomrule
\end{tabular}
\end{table*}

The bonded wafer pairs of imec test the theory best.
For the bonds of $1.3\,\mu$m and $550$ nm the predicted rises contain the measured $38.5$, $49.2$ and $28.3$ K/W.
With the same inputs, however, the ratio between the chips with $5$ and $50\,\mu$m of top silicon is $1.53$ to $1.61$ against the measured $1.28$.
On a hot spot of imec the single die comes out $11$ to $39$ percent high with a diode read at the centre of the heater.
 With a reading averaged over the heater it lies $-6$ to $+10$ and $+5$ to $+18$ percent from the measured values for the two heaters.
The ratio of the thinned to the single die, $1.26$ to $1.89$ and $1.18$ to $1.53$ for the two heaters, misses the measured $2.41$ and $2.08$ with either reading. On the via arrays of the same die the dense array and the gain of the vias lie inside the predicted ranges. The case without vias lies $3$ percent above its range, and the sparse array is missed by $12$ to $41$ percent.
The layer resistances of IBM add at the pitches of $50$ and $71\,\mu$m, as a layered product requires, and not at $100\,\mu$m.
On the three-chip stack of ASET one conductivity is calibrated on the spread load, and the predicted spot rises then fall short by up to $55$ percent, and by up to $73$ percent on the two-chip stack.
The rows on memory products test the input joint resistances rather than the theory, and the predicted internal gain of hybrid bonds is $3.5$ to $4.3$ times the measured one.

\section{Conclusion}\label{sec:conclusion}
A sink at the junction node maps the structure function in closed form.
 The inverse map removes a known path and an electrothermal feedback that follows the port temperature. At the loop gains $\pm 0.3$ it keeps the error of a passive measurement, where division by the measured power does worse, and at the gains near $0.05$ of copper heaters both do about as well.
 A stack of dies with laterally uniform layers is a layered product, so the quantities of product ports follow from one tridiagonal problem per lateral mode.
Under a budget, links follow the heat flow and sinks follow the temperature.
When every die dissipates and the faces are cooled, optimal links are sparse in the centre and dense at the faces, while sinks gather in the centre.
A concentrated load reverses the rule for links, and at the pitch of real via arrays the arrangement matters little.
The optimal layout of memory of a fixed power leaves free the region that the heat would make hottest, and this free space floats at one temperature away from the cooled faces.
At half density a central free space lowers the mean rise of a memory cube cooled on its faces by $47$ percent against a uniform layout, while regular and random layouts do slightly worse than uniform. In stacks of the HBM type the gain is $2$ to $4$ percent.
Against published measurements the predicted ranges contain the bonded wafer pairs of imec, the gain of a dense via array and the additivity of layer resistances at fine pitch.
They miss ratios between test chips, hot spots and the internal gain of hybrid bonds by the errors of Table~\ref{tab:hw}.
Table~\ref{tab:sources} gives the reason for each rule, and the supplement names the scripts and data of every prediction.
A measured heating curve with known feedback remains to be tested.

\section*{Data availability}

 Section~\ref{S-sec:repro} of the supplement lists the scripts and data behind every figure and table, with the versions of the software. The scripts are available from the author on request.

\section*{Acknowledgment}

 The author used the AI systems Claude Opus 5.5 and Claude Fable 5.2 (Anthropic). They drafted and revised text in all sections, wrote and ran the scripts behind all figures and tables, and helped to search the literature. The author is responsible for the content.

\clearpage
\setcounter{section}{0}\setcounter{figure}{0}\setcounter{table}{0}\setcounter{equation}{0}\setcounter{theorem}{0}
\renewcommand{\thesection}{S\arabic{section}}
\renewcommand{\thetable}{S\arabic{table}}
\renewcommand{\thefigure}{S\arabic{figure}}
\renewcommand{\theequation}{S\arabic{equation}}
\renewcommand{\thetheorem}{S\arabic{theorem}}
{\centering\Large Supplementary Material\par}
\vspace{1em}
This supplement holds the data of the models, the tensor formalism with its proofs, the proofs and checks of the density results, the arrangements of heat paths, further simulations, the details of every comparison with measurements and the implications.
Equations, figures, tables and results of the main text keep their numbers there.

\section{Models and their data}\label{S-sec:data}

Table~\ref{S-tab:net} gives the network of eight cells of Figure~\ref{fig:hbm} with unrounded values.
The cells are $11$ mm deep, and the materials follow \cite{HY26,CLA26,SMK25}.
The laminate and the layers below it are replaced by one film directly under the base die, with the coefficient of the laminate film.
In series these layers add less than one percent to the resistance of that film, but spreading below the base die raises its conductance by a factor of $2.5$ to $5$, which lowers $R_p$ by $5$ to $13$ percent. We estimated this spreading with the data of \cite{CLA26} and the lateral modes of Proposition~\ref{prop:product}, for square interposers and laminates $20$ to $60$ mm wide with the stack at the centre or at an edge. Each core die includes the bonding layer below it, and the lid includes the thermal interface material. Across these layers the resistances add in series, and along them the conductivities are averaged by thickness. The processor beside the stack heats the interposer as well, and by linearity its heat adds a separate rise that the network leaves out.

\begin{table}[!t]
\centering
\footnotesize
\caption{The network of eight cells of Figure~\ref{fig:hbm}. Heat capacities follow from the layers. The values of $\rho c_p$ are  $1.659$ for silicon, $2.0$ for the bonding layers and the interface material, $1.71$ for the molding compound and $3.44$ MJ/(m$^3$K) for copper.}\label{S-tab:net}
\begin{tabular}{lc}
\toprule
Cell & Heat capacity (J/K)\\
\midrule
PHY strip $p$ & $3.285\cdot 10^{-3}$\\
rest $b$ of the base die & $2.409\cdot 10^{-2}$\\
core dies $d_1,\dots,d_4$ & $1.210\cdot 10^{-2}$ each\\
molding compound $m$ & $6.433\cdot 10^{-3}$\\
lid $\ell$ & $1.474$\\
\midrule
Edge & Conductance (mW/K)\\
\midrule
$p$--$b$, $p$--$m$, $p$--$g$ & $30.62$, $115.5$, $3.30$\\
$b$--$d_1$, $b$--$g$ &  $36004$, $24.2$\\
$d_i$--$d_{i+1}$, $d_4$--$\ell$ & $20530$, $7119$\\
$d_i$--$m$ for each $i$ & $0.6335$\\
$m$--$\ell$, $\ell$--$g$ & $105.4$, $2902$\\
\bottomrule
\end{tabular}
\end{table}

We use a finite volume model of a high bandwidth memory stack with $68200$ cells. It is three-dimensional, with $44\times 50$ lateral cells of $0.25$ mm and $31$ layers of one cell each, namely a laminate, copper pillars, an interposer, the interface below the base die, the base die, twelve bonding layers and core dies, the interface material and the lid. The laminate, the pillars and the interposer are cut to this footprint, so the spreading below the stack, estimated above for the network of eight cells, is left out. Raising the laminate film by the factors $2.5$ to $5$ of that estimate lowers the resistance of the strip by $3$ to $8$ percent and the largest temperature rise by $4$ to $9$ percent. Twelve core dies of $11$ mm by $11$ mm lie on a base die, and a strip of the base die of width $1.5$ mm holds the PHY. The conductivities, layers and film coefficients follow published package studies \cite{HY26,CLA26,SMK25}. In this model, adding the black-body term of $105\,^\circ$C to both cooled faces changes the maximum temperature and the resistance of the strip by less than $0.2$ percent. The heat capacities are assumed, with $1.66$ and $3.44$ MJ/(m$^3$\,K) for silicon and copper \cite{BLID11}.

The computations of this section are computer-assisted.
The cross-section uses the stack of Figure~\ref{fig:hbm} on a finer grid of $196$ cells, which are $11$ mm deep.
The PHY strip has $3$ columns of $0.5$ mm, and the core dies have $11$ columns of $1$ mm.
The base die has two layers of $60\,\mu$m.
Above it four bonding layers of $16\,\mu$m alternate with four core dies of $41\,\mu$m.
Each bonding layer has a microbump layer of $13\,\mu$m and a back end of line of $3\,\mu$m, with their conductivities in series across it and in parallel along it \cite{CLA26}.
The thermal interface material is $0.2$ mm thick, and the lid has three layers of $1$ mm.
The heat capacities  follow from the values of $\rho c_p$ in the caption of Table~\ref{S-tab:net}, with $1.71$ MJ/(m$^3$\,K) for the molding compound and $2.0$ MJ/(m$^3$\,K) for the bonding layers and the interface material. The conductivities are $145$ W/(m\,K) for silicon, $400$ for copper, $0.8$ for the molding compound and $9.71$ for the interface material, and the bonding layers have $3.21$ along and $2.85$ across.
The port $u$ is the middle cell of the PHY strip in the upper layer of the base die, and $R_u=6.689$ K/W.
The strip $p$ of the three cells of the PHY strip in this layer, weighted by volume, has $R_p=5.715$ K/W.
On grids refined by $m$ in both directions, $R_p$ converges, as  Figure~\ref{S-fig:product}(a) shows.  The resistance $R_u$ is not monotone for small $m$, with $6.854$, $6.362$, $6.559$ and $6.348$ K/W for $m=2$ to $5$. It then grows with a slope per unit of $\ln m$ that approaches $\displaystyle\frac{1}{2\pi kD}$ of a line source in silicon from below, within $5$ percent at $m=45$.

\section{Tensor formalism and proofs}\label{S-sec:tensor}

\subsection{Layered products}

Definition~\ref{def:product} of the main text covers the following example.

\begin{example}\label{S-ex:grid}
Consider a block of one material with conductivity $k$ and heat capacity $\rho c_p$ per volume, on a tensor grid with the widths $w_i$, the depths $v_l$ and the heights $h_j$.
Fix an area $A_0$ and let $V_1$ be the one-dimensional grid of the widths with the cross-section $A_0$, so that it has the conductances $\displaystyle\frac{2kA_0}{w_i+w_{i+1}}$ and the capacities $\rho c_pA_0w_i$.
Build $V_2$ from the depths and $V_b$ from the heights in the same way, and put $c_0=\rho c_pA_0^{3/2}$.
Then the Cartesian product with $n=2$ and $\Theta_1=\Theta_2=I$ has the conductances $\displaystyle\frac{2kv_lh_j}{w_i+w_{i+1}}$ in the first direction, the corresponding ones in the other two directions, and the capacities $\rho c_pw_iv_lh_j$ of Section~\ref{sec:setting}.
For a cross-section of depth $D$, as in Figure~\ref{fig:hbm}, take $n=1$, the cross-section $A$ for both factors and $\displaystyle c_0=\frac{\rho c_pA^2}{D}$.
A film on a whole face is a sink at an end of one factor.
Now let the layer $j$ have the lateral conductivities $k_{1,j}$ and $k_{2,j}$, the vertical conductivity $k_{b,j}$ and the heat capacity $c_j$ per volume.
Build $V_b$ from the heights with $k_{b,j}$ and $c_j$, and build $V_1$ and $V_2$ with one reference material.
Let $\theta_{i,j}$ be the ratio of $\displaystyle\frac{k_{i,j}}{c_j}$ to the same ratio for the reference material.
Then the layered product is the network of Section~\ref{sec:setting} for this stack of layers.
The stack of Section~\ref{sec:practice} is such a layered product, except for the molding compound above the PHY strip.
The construction needs the same widths and depths in every layer and one material across each layer.
It excludes via arrays, molding compound beside the dies and dies of different footprints, and a film on a side face unless the film is proportional to $\theta_{i,y}C_y$.
A film on a side face of a real stack is in general not of this form, so the construction leaves such films out.
\end{example}

\begin{proof}[Proof of Proposition~\ref{prop:product}]
(i) Diagonal matrices commute and $C^{-1/2}=c_0^{\,n/2}\,C_1^{-1/2}\otimes\dots\otimes C_n^{-1/2}\otimes C_b^{-1/2}$.
Hence the term $i$ of $C^{-1/2}LC^{-1/2}$ is $I\otimes\dots\otimes S_i\otimes\dots\otimes I\otimes\Theta_i$, and the last term is $I\otimes\dots\otimes I\otimes S_b$.
The formulas for $\xi$ and $\gamma$ follow from $C^{-1}=c_0^{\,n}\,C_1^{-1}\otimes\dots\otimes C_n^{-1}\otimes C_b^{-1}$.

(ii) Let $F^i_{\lambda}$ be the spectral projections of $S_i$.
The matrices $S_i$ act on different factors, and the products $F^1_{\lambda_1}\otimes\dots\otimes F^n_{\lambda_n}$ are their joint spectral projections.
By (i) we have
\[
(s+S)^{-1}=\sum_{\lambda}F^1_{\lambda_1}\otimes\dots\otimes F^n_{\lambda_n}\otimes\left(s+\sum_i\lambda_i\Theta_i+S_b\right)^{-1},
\]
where each inverse exists since $S_b$ is positive definite and the $\Theta_i$ are nonnegative.
By \cite[(2)]{KanA} and (i) the impedance $Z_p(s)=\gamma\,\xi^{\mathsf T}(s+S)^{-1}\xi$ is the sum over $\lambda$ of $\gamma\prod_i\xi_i^{\mathsf T}F^i_{\lambda_i}\xi_i$ times $\xi_b^{\mathsf T}(s+\sum_i\lambda_i\Theta_i+S_b)^{-1}\xi_b$.
The last factor is $Z^\lambda_b(s)$ divided by $\gamma_b$, since $C_b$ commutes with the $\Theta_i$.

(iii) For $\Theta_i=I$ all terms of $S$ commute, so $e^{-tS}=e^{-tS_1}\otimes\dots\otimes e^{-tS_n}\otimes e^{-tS_b}$.
Since $p^{\mathsf T}K(t)p=\gamma\,\xi^{\mathsf T}e^{-tS}\xi$, part (i) gives the product formula.
Its two sides are $\gamma$ times the Laplace transforms of $\mu_p$ and of $\mu_1*\dots*\mu_n*\mu_b$, and a finite measure on $[0,\infty)$ is fixed by its Laplace transform.

(iv) We have $\alpha_1=\int\lambda\,d\mu_p$, which is the sum of the means by (iii), and \cite[Lemma~4]{KanA} gives the first stage.
\end{proof}

Part (iii) is the discrete form of the product solutions of Newman for bricks and cylinders \cite{Ne36}, \cite[Chapter 5]{BLID11}. It is also the discrete form of the fact that the Laplacian spectrum of a Cartesian product of graphs consists of the sums of the eigenvalues of the factors \cite{BH12}.
The same separation underlies the tensor product methods of Lynch, Rice and Thomas for difference equations \cite{LRT64}.

Part (ii) is a discrete form of the integral transform method for layered media \cite{MABDM00} and of the Fourier series solutions for multilayer bodies with orthotropic layers \cite{MYC04,BMW14}, with the lateral modes in place of the Fourier modes.
A lateral mode with the eigenvalues $\lambda_1,\dots,\lambda_n$ acts on the layers as the sink $C_y\sum_i\lambda_i\theta_{i,y}$ at each layer $y$.
In Example~\ref{S-ex:grid} this sink is proportional to the lateral conductances $k_{i,j}h_j$ of the layer.
For a path $V_b$ each $Z^\lambda_b(s)$ is a tridiagonal problem.
A port impedance therefore needs eigendecompositions of the sizes $|V_1|,\dots,|V_n|$ and, for each $s$, one tridiagonal solve of the size $|V_b|$ for each lateral mode.
We checked part (ii) for $n=2$ on random networks whose layers all have different weights $\theta_{1,y}\neq\theta_{2,y}$, conductances and capacities.
It agrees with a direct solve within $1.5\cdot 10^{-14}$ in relative terms, at $s=0$ and at one positive $s$.
For a port put $a_p(t)=p^{\mathsf T}K(t)p$ and $\displaystyle\zeta_p(t)=-2t\,\frac{\dot a_p(t)}{a_p(t)}$.
By Proposition~\ref{prop:product}(iii) a Cartesian product has $\zeta_p=\zeta_{p_1}+\dots+\zeta_{p_n}+\zeta_{p_b}$.

\subsection{Rooted products and cooled layers}

In this subsection and the next we take $n=1$.
We write $(L_a,C_a)$, $S_a$, $\mu_a$ and $\gamma_a$ for the lateral factor, which may itself be a product of networks, and $\Theta$ for $\Theta_1$.

\begin{proposition}\label{S-prop:rooted}
Let $(L_G,C_G)$ be a network on $V_G$, and let $H$ be a network with a root $r$. The root is identified with a cell below, so its own capacity plays no role.
Write $L_H$ in blocks for $r$ and for the other nodes, with the entry $\ell$ at $r$, the column $-b$ and the block $L^\circ_H$, and let $C^\circ_H$ hold the capacities of the other nodes.
Assume that $L^\circ_H$ is positive definite, and put $Y_H(s)=\ell-b^{\mathsf T}(L^\circ_H+sC^\circ_H)^{-1}b$, the admittance of $H$ at $r$.
Fix $c_H>0$ in J/K, and attach to every cell $v$ of $V_G$ a copy of $H$ with all conductances and capacities multiplied by $\displaystyle\frac{C_v}{c_H}$, with its root identified with $v$.
Put $\displaystyle\sigma(s)=s+\frac{Y_H(s)}{c_H}$.
Then every port $p$ on $V_G$ has $Z_p(s)=Z^G_p(\sigma(s))$ for $s\geq 0$, where $Z^G_p$ is the impedance of $p$ in $(L_G,C_G)$, and $\displaystyle\frac{d\sigma}{ds}\geq 1$.
\end{proposition}

Godsil and McKay found the characteristic polynomial of a rooted product of graphs \cite{GM78}, and Proposition~\ref{S-prop:rooted} is its analogue for impedances.
The rooted product is also the layered product with $n=1$ and $\Theta=e_re_r^{\mathsf T}$ of Definition~\ref{def:product}, after scaling the network of $V_a$, and Proposition~\ref{S-prop:rooted} then follows from Proposition~\ref{prop:product}(ii) for ports on $V_a\times\{r\}$.
Equal fins on a heat sink and equal bumps on every cell of a face are rooted products in this sense when their sizes follow the capacities of the cells, as for equal fins on cells of equal size.

\begin{corollary}\label{S-cor:face}
Let $L$ and $C$ form a Cartesian product, let $u\in V_b$ and let $p=p_a\otimes e_u$.
Fix $s\geq 0$ and add the sink $\displaystyle\frac{\eta}{c_0}C_x$ at every cell $(x,u)$, with $\eta\geq 0$. Then
\[
Z'_p(s)=c_0\gamma_a\int\frac{Z_{e_u}(s+\lambda)}{1+\eta Z_{e_u}(s+\lambda)}\,d\mu_a(\lambda)\leq\frac{Z_p(s)}{1+\dfrac{\eta Z_p(s)}{c_0\gamma_a}},
\]
where $Z_{e_u}$ is the impedance of $u$ in $V_b$.
For $\eta>0$ equality holds if and only if $\mu_a$ is a point mass.
\end{corollary}

The added sinks are a film when $u$ is an end of $V_b$ and $\eta$ is constant.
They are channels across the layer $u$ when $u$ lies inside, and equal pendants of Proposition~\ref{S-prop:rooted} when $\eta$ is a multiple of $Y_H(s)$.
Let $p_a$ be proportional to $C_a$ on a set $J$ of cells.
Then $\displaystyle\frac{\eta}{c_0\gamma_a}$ is the total sink added under $J\times\{u\}$.
The bound says that cooling the whole layer helps the port at least as much as the cooling under the port would, if the port were one isothermal cell with this sink as in \cite[Theorem~11(i)]{KanA}.

\begin{proof}[Proof of Proposition~\ref{S-prop:rooted}]
Eliminating the other nodes of a copy is a Schur complement, the Kron reduction of \cite{DB13}.
It turns the copy at $v$ into the sink $\displaystyle\frac{C_v}{c_H}Y_H(s)$ at $v$, since scaling a network scales its admittance.
Hence the block of $(L+sC)^{-1}$ on $V_G$ is the inverse of $L_G+\sigma(s)C_G$.
Finally $\displaystyle\frac{dY_H}{ds}=b^{\mathsf T}M^{-1}C^\circ_HM^{-1}b\geq 0$ with $M=L^\circ_H+sC^\circ_H$, so $\displaystyle\frac{d\sigma}{ds}\geq 1$.
\end{proof}

\begin{proof}[Proof of Corollary~\ref{S-cor:face}]
The added sinks form the matrix $\displaystyle\frac{1}{c_0}C_a\otimes\eta e_ue_u^{\mathsf T}$, so the new network is the Cartesian product of $(L_a,C_a)$ and $(L_b+\eta e_ue_u^{\mathsf T},C_b)$ at this $s$.
In the second factor the impedance of $u$ becomes $\displaystyle\frac{Z_{e_u}}{1+\eta Z_{e_u}}$ by \cite[Theorem~11(i)]{KanA}, and Proposition~\ref{prop:product}(ii) and (iii) give the identity.
The function $\displaystyle f(z)=\frac{z}{1+\eta z}$ is concave for $z\geq 0$, and $\displaystyle\int Z_{e_u}(s+\lambda)\,d\mu_a(\lambda)=\frac{Z_p(s)}{c_0\gamma_a}$ by Proposition~\ref{prop:product}(ii).
Jensen's inequality gives the bound.
For $\eta>0$ the function $f$ is strictly concave and $Z_{e_u}$ is strictly decreasing, so equality forces $\mu_a$ to have one atom.
\end{proof}

\subsection{Periodic stacks}

Let a layered product have no sink in $V_a$.
For an eigenvalue $\lambda$ of $S_a$, Proposition~\ref{prop:product}(ii) leads to the path $V_b$ with the added sinks $\lambda\theta_yC_y$.
Going down through a node with the sink $\sigma$ maps the temperature and the upward heat flow $(T,F)$ by $\begin{pmatrix}1&0\\ \sigma&1\end{pmatrix}$.
Going down through a conductance $g$ maps them by $\begin{pmatrix}1&g^{-1}\\ 0&1\end{pmatrix}$.
The product of these matrices over a slab of layers is its transfer matrix $M(\lambda)$, the steady form of the thermal quadrupoles of \cite{MABDM00}.

\begin{proposition}\label{S-prop:periodic}
Let the layers of a layered product without a sink in $V_a$ be a bottom part, $N$ copies of a slab and a top part, from the bottom up, and let $V_b$ have sinks only at its two ends.
Let a steady load lie in the bottom part, and let $\lambda_1$ be the smallest positive eigenvalue of $S_a$.
Then there are numbers $a_x$, $b_x$ and $c\geq 0$, with $c$ independent of $x$, such that every cell $x$ of the bottom part has the steady temperature
\begin{gather*}
T_x(N)=\frac{a_x+b_xN}{1+cN}+O(\rho^N),\\ \rho=e^{-2q},\qquad 2\cosh q=\operatorname{tr}M(\lambda_1).
\end{gather*}
If the bottom part has no sink, then $c=0$ and $b_x=Pr_s$ for every $x$, where $P$ is the total power and $r_s$ is the resistance of a slab between its two faces held isothermal.
\end{proposition}

\begin{proof}[Proof of Proposition~\ref{S-prop:periodic}]
As in the proof of Proposition~\ref{prop:product}(ii), $L^{-1}$ is the sum over the eigenvalues $\lambda$ of $S_a$ of $c_0\,C_a^{-1/2}F^a_\lambda C_a^{-1/2}\otimes(L_b+\lambda C_b\Theta)^{-1}$.
Hence $T_x(N)$ is a sum of fixed multiples of steady temperatures in the bottom part of the path $V_b$ with the sinks $\lambda C_b\Theta$, one term for each $\lambda$.
Fix $\lambda$. The bottom part sees the rest of the path through an admittance $Y_N$ at its top layer.
By Cramer's rule its temperatures are linear fractional in $Y_N$, with a denominator common to all its layers.
The top part has an admittance $y>0$, which gives $F=yT$ at the top of the slabs.
Hence the pair $(T,F)$ at the bottom of the slabs is a multiple of $M(\lambda)^N(1,y)^{\mathsf T}$, and $Y_N$ is the ratio of its two entries.

For $\lambda=0$ a slab has no sink, so $M(0)=\begin{pmatrix}1&r_0\\0&1\end{pmatrix}$ with its series resistance $r_0$, and $\displaystyle Y_N=\frac{1}{Nr_0+y^{-1}}$.
The temperatures are then linear fractional in $N$ with a common denominator, which is constant if and only if the bottom part has no sink.

For $\lambda>0$ every layer of a slab has a positive sink.
Then $M(\lambda)$ is a product of the matrices above with $\sigma>0$ and $g>0$, so it has positive entries, determinant $1$ and trace above $2$.
Its eigenvalues are $e^{\pm q(\lambda)}$ with $q(\lambda)>0$, and the positive vector $(1,y)^{\mathsf T}$ has a positive component along the eigenvector of $e^{q(\lambda)}$.
Hence $Y_N$ converges with the error $O(e^{-2q(\lambda)N})$, and so do the temperatures, whose denominator stays positive.
The entries of the factors of $M(\lambda)$ do not decrease with $\lambda$, so $q(\lambda)\geq q(\lambda_1)$ for $\lambda\geq\lambda_1$.
The terms with $\lambda>0$ are therefore constant up to $O(\rho^N)$, and adding constants keeps the form of the term of $\lambda=0$.

If the bottom part has no sink, the whole power $P$ crosses every slab.
The term of $\lambda=0$ is the average temperature of a layer weighted by $C_a$, and one more slab raises it by $Pr_s$ in every layer of the bottom part.
Hence $b_x=Pr_s$.
\end{proof}

For $n\geq 2$ the lateral mode with the eigenvalues $\lambda_1,\dots,\lambda_n$ adds the sink $C_y\sum_i\lambda_i\theta_{i,y}$ at each layer, and the proof carries over.
Then $\rho$ is the largest value of $e^{-2q}$ over the lateral modes in which one factor has its smallest positive eigenvalue and the other factors have the eigenvalue $0$.
When the slabs differ, the temperatures follow from a product of different transfer matrices, one for each slab, and Section~ \ref{S-sec:bondextra} uses this to rank the bonding layers.
For the $4$ to $16$ dies of memory stacks the geometric terms have not yet died out, and a film under the stack bends the growth through the term $\displaystyle\frac{a_x+b_xN}{1+cN}$.
There the robust prediction is the slope $Pr_s$ per die when the bottom part has no sink.

\subsection{Electrothermal feedback and spread sinks}

\begin{proof}[Proof of Proposition~\ref{prop:electrothermal}]
The heat equation \cite[(1)]{KanA} becomes $C\dot T=-(L-\kappa pp^{\mathsf T})T+P_0p$, which is the change of Proposition~\ref{prop:ladder} with $d=-\kappa$, and $\kappa R_p<1$ means $\displaystyle d>-\frac{1}{R_p}$.
The Sherman--Morrison formula gives the impedance, and the apparent resistance is $\displaystyle R'_p=\frac{R_p}{1-\kappa R_p}$, so $\displaystyle\kappa>-\frac{1}{R'_p}$ and the converse map is admissible.
The matrix determinant lemma gives $\det(L-\kappa pp^{\mathsf T})=(1-\kappa R_p)\det L$, which is not positive for $\kappa R_p\geq 1$.
In a steady state $T_s=(L-\kappa pp^{\mathsf T})^{-1}pP_0$, which is a multiple of $Gp$ by the Sherman--Morrison formula, so $T_s=P_sGp$ with the steady power $P_s=P_0+\kappa\,p^{\mathsf T}T_s$.
After the switch $C\dot T=-LT$, so $T(t)=P_se^{-tC^{-1}L}Gp$, and $p^{\mathsf T}e^{-tC^{-1}L}Gp=R_p-h_p(t)$ as in \cite[Example~24]{KanA}.
\end{proof}

\begin{remark}\label{S-rem:matched}
 The proofs of \cite[Theorem~11(ii)]{KanA} and (iii) use only that $S'-S$ is a positive multiple of $\xi\xi^{\mathsf T}$, and Proposition~\ref{prop:ladder} allows every multiple above $\displaystyle-\frac{\gamma}{R_p}$. For a general port $p$ this is the change $L'=L+\delta\,pp^{\mathsf T}$ with $\eta=\delta\gamma$. For a single cell it is a conductance to the coolant.  For several cells it is not a network of conductances, and \cite[Section~VI]{KanA} shows that a physical sink at one cell of a port with two cells does not keep the conclusion of Proposition~\ref{prop:ladder}. Proposition~\ref{prop:electrothermal} gives a physical source of the change $d\,pp^{\mathsf T}$ at a port of several cells.
\end{remark}

For sinks spread over a port in proportion to its weights, the error of the prediction has a bound.
\begin{proposition}\label{S-prop:spread}
Let $p$ be a port, $d>0$ and $s\geq 0$. Add the sink $dp_x$ at every cell $x$, and put $T=(L+sC)^{-1}p$ and $T'=(L+d\operatorname{diag}(p)+sC)^{-1}p$.
Let $Z=p^{\mathsf T}T$ and $Z'=p^{\mathsf T}T'$ be the impedances before and after, and let $\operatorname{Cov}_p$ and $\sigma_p$ be the covariance and the standard deviation under the weights $p$. Then
\begin{gather*}
Z'=\frac{Z}{1+dZ}-\frac{d\operatorname{Cov}_p(T,T')}{1+dZ},\\ \left|Z'-\frac{Z}{1+dZ}\right|\leq\frac{d\,\sigma_p(T)\,\sigma_p(T')}{1+dZ}.
\end{gather*}
\end{proposition}

For a single cell the covariance vanishes, and Proposition~\ref{S-prop:spread} reduces to \cite[Theorem~11(i)]{KanA}.
In general the prediction with the total sink $d$ is exact up to a term of second order in the spread of the temperatures over the port.
Take the strip $p$ and channels of $0.33$ W/K in proportion to volume, as from a film of $2\cdot 10^4$ W/(m$^2$\,K) over the footprint of the strip.
At $s=0$ the error of $\displaystyle\frac{R_p}{1+dR_p}$ is $0.85$ percent of $R'_p$ on the grid of this section and $1.35$ percent on the grid refined by $m=8$.
On these grids $\displaystyle\frac{\sigma_p(T)}{R_p}$ is $13$ and $16$ percent, and the bound exceeds the error by less than $0.2$ percent of the error.
Proposition~\ref{S-prop:spread} controls $Z(s)$ at real $s$, not the ladder or the structure function.

\begin{proof}[Proof of Proposition~\ref{S-prop:spread}]
The resolvent identity gives $\displaystyle Z'-Z=-d\sum_xp_xT'_xT_x$.
Since $\sum_xp_x(T_x-Z)=0$ and $\sum_xp_x(T'_x-Z')=0$, the sum equals $ZZ'+\operatorname{Cov}_p(T,T')$.
Solving $Z'-Z=-dZZ'-d\operatorname{Cov}_p(T,T')$ for $Z'$ gives the identity, and the inequality of Cauchy and Schwarz gives the bound.
\end{proof}

\section{Further simulations}\label{S-sec:simextra}

\subsection{Cooling at the junction}\label{S-sec:junction}

\begin{figure*}[!t]
\centering
\includegraphics[width=\textwidth]{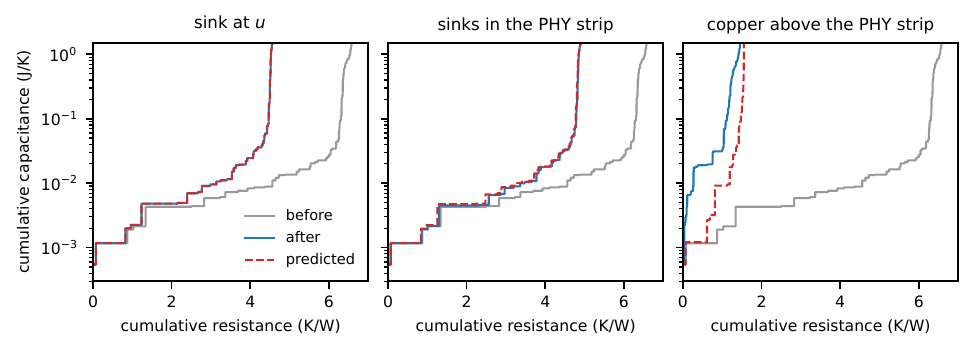}
\caption{Cumulative structure functions of the cell $u$ before a change, after it, and as predicted from the curve before it by Proposition~\ref{prop:ladder} with $\displaystyle d=\frac{1}{R'_u}-\frac{1}{R_u}$. The spectral measures are not binned. On the left a sink at $u$, in the middle sinks in the PHY strip, and on the right copper above the PHY strip.}\label{S-fig:practice}
\end{figure*}

Proposition~\ref{prop:ladder} predicts the structure function after a sink $d$ at the port from the structure function before it.
Each cumulative resistance $R$ moves to $\displaystyle\frac{R}{1+dR}$, and the capacitance of the stage there is multiplied by $(1+dR)^2$.
The sink can come from the design, as the conductance of a cooled face of Section~\ref{sec:setting}, or from the measured resistance after the change, as $\displaystyle d=\frac{1}{R'_u}-\frac{1}{R_u}$.
Figure~ \ref{S-fig:practice} compares the prediction with the computed structure functions for three changes.
We compare the resistances at which the two curves reach nine capacitances from $10^{-3}$ to $10^{-1}$ J/K.
The nine capacitances are spaced evenly in the logarithm, and the error at each of them is the distance between the predicted and the computed cumulative resistance, relative to the computed one. With $d$ taken from the computed $R'_u$ the prediction is a fit of one parameter. These numbers concern the single cell $u$ of this mesh, whose ladder depends on the mesh, as  Figure~\ref{S-fig:product}(a) shows.
\begin{enumerate}
\item A sink $\displaystyle d=\frac{3}{7R_u}$ at $u$.  The prediction is exact, as Proposition~\ref{prop:ladder} states. When the spectral measures are first merged into bins of $0.05$ decade, as for measured data, it agrees within $0.02$ percent. Binning merges the atoms whose time constants fall in one interval of $0.05$ decade into one atom with their total weight and total resistance.
\item Sinks of the same total conductance at the three cells of the PHY strip in the layer of $u$, as from cooling channels in that layer. Then $R'_u=5.017$ K/W, and the prediction is within $5.5$ percent of the computed resistance at each of the nine capacitances, and within $3.5$ percent after binning.
\item Copper in place of the molding compound above the PHY strip, which is a conducting path to the lid.  Then $R'_u=1.574$ K/W, but at the nine capacitances the prediction misses the cumulative resistance by $0.04$ to $0.92$ K/W, which is $32$ to $1744$ percent of the small true values. The copper adds capacitance at small resistance, which no sink at $u$ with the same resistance $R'_u$ does.
\end{enumerate}
Conversely, let the curve after a change equal the prediction with $\displaystyle d=\frac{1}{R'_u}-\frac{1}{R_u}$.
Then the two ladders agree, and \cite[(4)]{KanA} gives $\displaystyle Z'_{e_u}=\frac{Z_{e_u}}{1+dZ_{e_u}}$, so the port cannot tell the change from a sink at $u$.
Hence a pair of structure functions before and after a change shows whether the change acts as a sink at the port.
For sinks spread over a port in proportion to its weights, Proposition~\ref{S-prop:spread} bounds the error at real $s$, and on the strip the error of the resistance is $0.85$ to $1.35$ percent.

A change far from the port leaves the start of the ladder in place by \cite[Theorem~19]{KanA}, and the conducting path of item 3 adds capacitance near the start.

\subsection{Refined grids and published simulations}

Proposition~\ref{prop:product} predicts the dynamics of a port from its factors.
Let $u$ be a cell inside a block of one material, as in Example~\ref{S-ex:grid}.
Each normalized factor kernel, such as $\xi_a^{\mathsf T}e^{-tS_a}\xi_a$, equals $1$ at $t=0$ and decreases as the heat leaves the cell.
It decays like $t^{-1/2}$ while the heat spreads along a long path, and it levels off once the heat fills a bounded path without sinks \cite{CJ59}.

In two dimensions $\displaystyle e_u^{\mathsf T}K(t)e_u\approx\frac{1}{4\pi kDt}$ between the diffusion times of the cell and of the block.
Hence the step response grows by $\displaystyle\frac{1}{4\pi kD}$ per unit of $\ln t$, as for a line source \cite{CJ59}, and $Z_{e_u}(s)$ falls by the same amount per unit of $\ln s$.
Under refinement by $m$ in both directions the diffusion time of the cell falls like $m^{-2}$, and $R_u$ grows by $\displaystyle\frac{1}{2\pi kD}$ per unit of $\ln m$.
By \cite[Lemma~4]{KanA} the first stage of $u$ has $C_1=C_u$, which falls like $m^{-2}$, and $g_1=L_{uu}$, which stays the same for a cell inside the block.
Let a port $p$ be proportional to the capacities on a set $J$ of cells.
Then $C^{-1}p$ is constant on $J$, $C_1$ is the capacity of $J$, and $g_1$ is the total conductance of the edges that leave $J$ and of the sinks in $J$.
Refinement by $m$ splits each such edge into $m$ edges of the same conductance, so $C_1$ stays and $g_1$ grows by the factor $m$.
Hence the first stage of the strip moves to zero resistance, while that of a single cell keeps its resistance and loses its capacitance.

\begin{figure*}[!t]
\centering
\includegraphics[width=\textwidth]{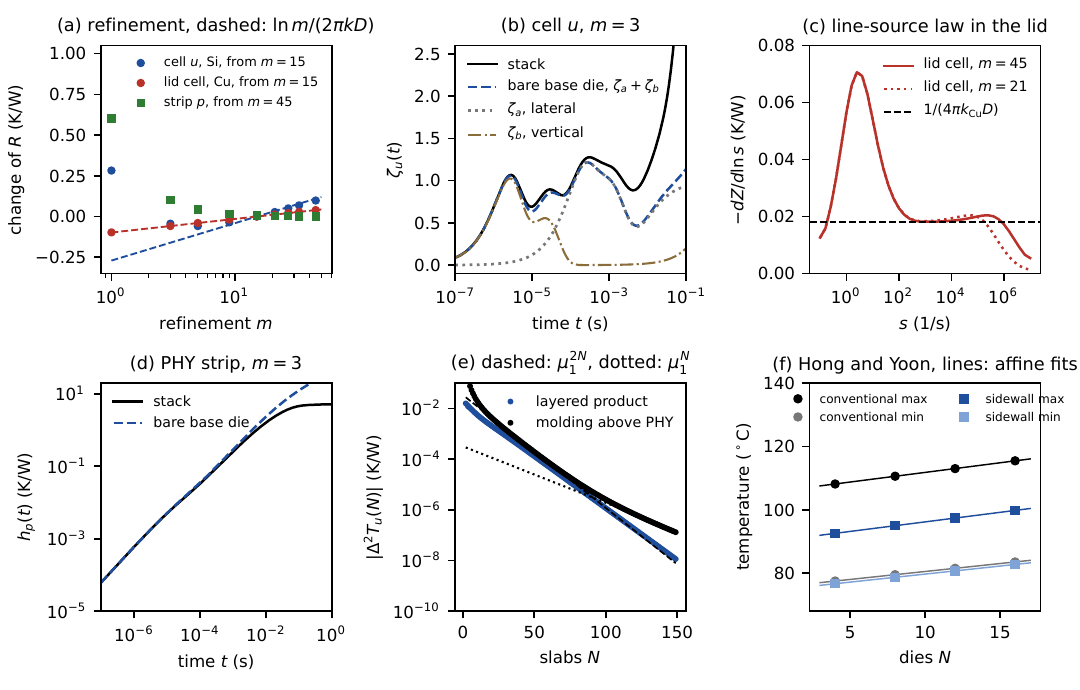}
\caption{Predictions of the product form against refined grids and published simulations. (a) Changes of resistance under refinement by $m$, with the predicted slopes dashed. (b) The log-slope $\zeta_u$ of the stack and of the bare base die at $m=3$. (c) The line-source law in the copper lid. (d) Step responses of the strip. (e) Second differences of the steady rise at $u$ against the number $N$ of slabs with an adiabatic bottom, and the rates $\mu_1^{2N}$ (dashed) and $\mu_1^N$ (dotted) of the transfer matrices. (f) Extremes of the finite element results of \cite{HY26} with affine fits.}\label{S-fig:product}
\end{figure*}

The stack of Section~\ref{sec:practice}, refined by $m$ in both directions, has $196m^2$ cells.
It is not a product, since the molding compound above the PHY strip changes the material within layers.
We test the predictions on it and on the finite element results of \cite{HY26}, and Figure~\ref{S-fig:product} shows the results.
The computations are computer-assisted.
\begin{enumerate}
\item Refinement. On the nine grids with $m$ from $1$ to $45$, the strip $p$ keeps $C_1=1.642\cdot 10^{-3}$ J/K, and its $g_1$ is $m$ times $41.62$ W/K, as predicted.
Its resistance converges, from $5.715$ K/W at $m=1$ to $5.113$ K/W at $m=45$, where the last step changes it by $0.02$ percent.
The cell $u$ keeps $g_1=L_{uu}=26.97$ W/K for $m\geq 3$, and its resistance grows by $0.0951$ K/W per unit of $\ln m$ from $m=33$ to $45$.
The prediction $\displaystyle\frac{1}{2\pi kD}=0.0998$ K/W, with $k=145$ W/(m\,K) for silicon, is approached slowly, since the cells of the strip are $8.3$ times wider than high.
In the copper lid the cells are square.
A cell in its middle has $g_1=17.6$ W/K on every grid, and its resistance grows by the predicted $0.0362$ K/W per unit of $\ln m$, within $0.3$ percent from $m=3$ on.
The law in $\ln m$ belongs to these cross-sections in two dimensions, and in a model in three dimensions the resistance of a single cell grows like $m$.
\item Dynamics. On the grid with $m=3$ the base die alone, with its bottom film and no layers above it, is a Cartesian product of two one-dimensional factors.
Figure~\ref{S-fig:product}(b) shows $\zeta_u$ of the stack and the prediction $\zeta_{a}+\zeta_{b}$ of the bare base die.
The heat spreads first in the vertical factor and then in the lateral one, and $\zeta_u$ of the stack stays between $0.69$ and $1.28$ from $1\,\mu$s to $10$ ms.
It follows the prediction within $0.07$ up to $0.3$ ms.
The step responses of $u$ and of the strip stay within $5$ percent of the prediction up to $0.2$ ms and $0.08$ ms, after which the heat enters the layers above the base die.
The cell $u$ shows no line-source law.
In the lid, $\displaystyle-\frac{dZ_{e_v}}{d\ln s}$ of the middle cell $v$ lies within $2$ percent of $\displaystyle\frac{1}{4\pi k_{\mathrm{Cu}}D}=0.0181$ K/W for $630\leq s\leq 6300$ per second at $m=45$.
This window is wider than at $m=21$, as Figure~\ref{S-fig:product}(c) shows.
\item Periodic stacks. We stack $N=1,\dots,150$ slabs of a bonding layer and a core die between the base die and the interface material, with the load $1$ W in the strip.
We remove the film under the base die, so that $c=0$ in Proposition~\ref{S-prop:periodic}.
With this film $c>0$, and the term $\displaystyle\frac{a_x+b_xN}{1+cN}$ adds second differences that decay only like $N^{-3}$.
With core materials above the strip the stack is a layered product.
The second differences of $T_u(N)$ then shrink by the factor $\mu_1^2=0.910$ of Proposition~\ref{S-prop:periodic} from $N\approx 60$ on, where $\mu_1=0.954$ is the slowest eigenvalue of the transfer matrix inside the unit disc.
Every cell below the stack rises by $r_s=0.0429$ K/W per slab, as Proposition~\ref{S-prop:periodic} states.
With molding compound above the strip the stack is not a layered product, and its block transfer matrix has size $28$.
Its slowest eigenvalue inside the unit disc is $\mu_1=0.950$, and the second differences shrink by $0.903$ near $N=35$ but by $0.946$ near $N=140$.
Their decay approaches $\mu_1^N$ rather than $\mu_1^{2N}$, so here the uniform mode couples to the lateral ones.
Every cell below the stack still rises at one rate, $0.0482$ K/W per slab.
The two layouts differ in the material above the strip, so the difference of $12$ percent between their rates is not an error of the layered product.
It shows how much this rate can change when a stack leaves the class of layered products.
\item Published simulations. The largest temperatures that Hong and Yoon report for $N=4$ to $16$ dies grow affinely in $N$ within $0.07$ K \cite{HY26}. A layered product predicts this, but so does a one-dimensional series, so these results do not test the product form.
\end{enumerate}

\section{Density and arrangement of heat paths}\label{S-sec:density}

\subsection{Proofs}\label{S-sec:densityproofs}
The proofs of Theorems~\ref{thm:density}, \ref{thm:centre} and~\ref{thm:free} and of Lemma~\ref{lem:monotone} are Theorems~25, 27 and~28 and Lemma~26 of the companion paper \cite{KanA}, in its Section~VII.
There Lemma~26 is stated for a network $A\otimes\Theta+D\otimes M$ with a positive diagonal $D$ on the path, which covers each lateral factor of a layered product with $D$ the capacities of its cells.
Part (iii) of Theorem~\ref{thm:centre} follows from parts (iii) and (iv) of Theorem~27 there, since an optimal allocation may be taken laterally uniform and the stack is then a path of layers with sinks only at its faces.
The companion paper also relates the rules to the total effective resistance of Ghosh, Boyd and Saberi \cite{GBS06,GBS08} and to resistance centrality.
It gives exact free layouts of a slab and a ball in its Example~29 and proves Proposition~\ref{S-prop:radial} as its Proposition~31.

\subsection{Checks and limits}\label{S-sec:densitychecks}

We checked Lemma~\ref{lem:monotone} on $2000$ random networks $A\otimes W+I\otimes M$, with a weighted path $A$ of $4$ to $15$ cells and random sinks at its ends, a random positive diagonal $W$ and a random cross-section $M$ of $1$ to $6$ cells.
The smallest increment of the heat flow along a line, relative to the largest flow, was $1.4\cdot 10^{-4}$.
Both hypotheses are needed.
Heat at one position of the axis gave a decrease of the flow in $1805$ of the $2000$ networks, and axial conductances that change from line to line gave one in $344$ of $500$.

On a chain of $21$ cells with uniform heat, sequential quadratic programming finds optimal links that fall and then rise for two cooled ends and rise toward the only cooled end.
They satisfy the formula of Theorem~\ref{thm:density}(ii) within $3\cdot 10^{-6}$ of the largest conductance, and they lower the heat-weighted rise by $17$ to $19$ percent below a uniform layout.
The optimal sinks fill the cells $2$ to $18$ with two cooled ends and $0$ to $17$ with only the last end cooled, with a flat temperature there and equal sinks inside.

Take a cube of $13^3$ cells cooled on all six faces, with links graded by planes. The optimum for the mean rise uses the planes next to each face with the weights $1.00$, $0.52$ and $0.14$ from the face inward and nothing in the middle.
It lowers the mean rise by $14.5$ percent below a uniform layout, while a centre-dense profile raises it by $17$ percent and a surface-dense one lowers it by $11$ percent.
The optimum for the peak rise is surface-dense as well but flatter, with the weights $1.00$, $0.81$, $0.66$, $0.50$, $0.28$ from the face inward.
With one value per edge on a cube of $15^3$ cells, the optimality criteria iteration meets the conditions of Theorem~\ref{thm:density}(ii) within $2\cdot 10^{-14}$.
Its links lie at the centres of the faces, with the mean weights $1.00$, $0.56$, $0.27$, $0.10$, $0.02$ from a face inward and none at the edges and corners of the faces.
The bound of Theorem~\ref{thm:density}(iii) held in every case and exceeded the true distance from the optimum by factors of $2.5$ to $14$.

\begin{figure*}[!t]
\centering
\includegraphics[width=\textwidth]{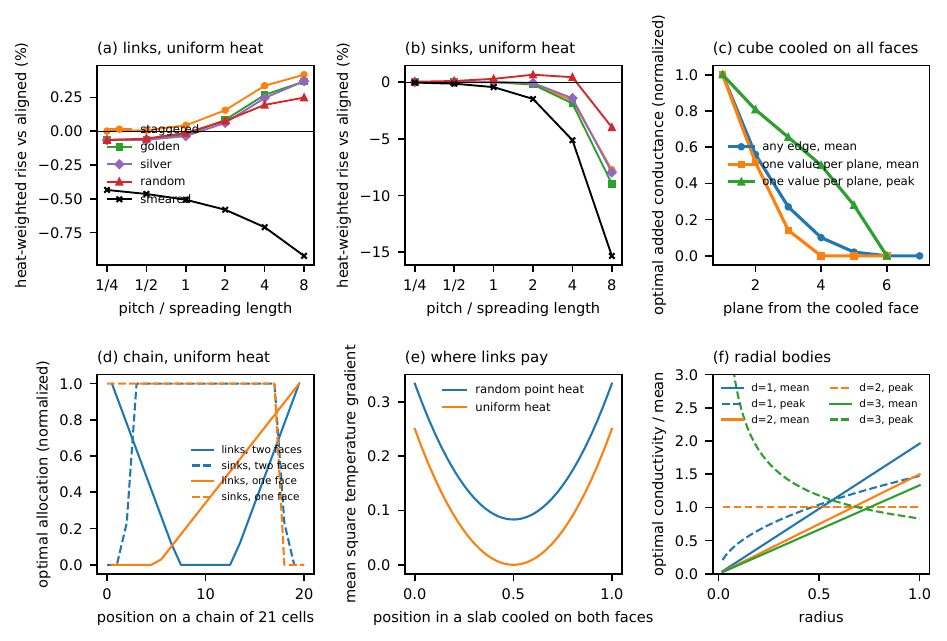}
\caption{Checks of the density results. (a), (b) Heat-weighted rise under uniform heat against the aligned arrangement for links and sinks in four tiers, against the pitch over the spreading length. (c) Optimal links of a cube cooled on all faces, for one value per edge and for one value per plane, against the plane from the face. (d) Optimal links and sinks on a chain of $21$ cells. (e) Mean square temperature gradient in a slab under a point load at a random position and under uniform heat. (f) Optimal radial conductivities of Proposition~\ref{S-prop:radial}.}\label{S-fig:density}
\end{figure*}

For a load at a random cell, $\Gamma=I/N$, the optimal links of a cube of $11^3$ cells are almost uniform and slightly denser in the middle, with the weight $0.70$ next to a face. They gain only $0.06$ percent over a uniform layout.
On a slab cooled at both faces the mean square temperature gradient of a point load at a random position is $\displaystyle\frac{(1-x)^3+x^3}{3}$ at the position $x$. It grows toward both faces, so links on a chain still grow toward the faces under such loads.
Figure~\ref{S-fig:density} shows these results.

\begin{proposition}\label{S-prop:radial}
Let a ball of radius $1$ in $d$ dimensions carry the load $1$ per volume, with the temperature $0$ on its boundary, and let its conductivity $k(r)$ depend only on the radius and have a fixed mean.
The mean rise is smallest for $k$ proportional to $r$, with the ratio $\displaystyle\frac{d(d+2)}{(d+1)^2}$ to the rise at uniform $k$.
The rise at the centre is smallest for $k$ proportional to $r^{1-d/2}$, with the ratio $\displaystyle\frac{8d}{(d+2)^2}$.
\end{proposition}

The proof is \cite[Proposition~31]{KanA}.

In three dimensions the best profile for the peak is dense in the centre, against the rule of Theorem~\ref{thm:centre}, but it gains only $4$ percent, while the best profile for the mean gains $6.25$ percent.
In one dimension both are dense at the faces.

\subsection{Better bonds}\label{S-sec:bondextra}

Better bonding layers cost more, and a stack may use them on some interfaces only \cite{LSY26}.
A better bond is a link at an interface between two floors.
We took twelve core dies of $0.5$ W each on a base die, with the layers of Section~\ref{sec:application} and a lid on top.
The base die carries $4$ W in a PHY strip of width $1.5$ mm at one edge and $3$ W spread over its area.
Every interface has the resistance $4.2$ mm$^2$K/W of microbumps with underfill \cite{OCW20}, and a better bond halves it.
For the mean rise over the PHY strip we computed all $2^{12}=4096$ choices from the cosine modes of the footprint and transfer matrices through the layers, the continuum form of Proposition~\ref{prop:product}(ii).
The best choices fill the interfaces from both ends and leave the middle last, first the four interfaces above the base die, then the top one, then the fifth and the eleventh.
Links follow the heat flow, as Theorem~\ref{thm:density} states.
With the strip as the probe, a better bond gains the product of the heat flow of the load and that of a unit source at the strip.
This product is large next to the strip, where its heat has not yet spread sideways, and next to the lid, where the heat of all dies has joined.
Ranking the interfaces by the gain of one better bond reproduces the best choice within $0.004$ K for five power maps, while choosing the top interfaces first loses up to $0.18$ K.
The best choices still fill from both ends with better bonds of $1.0$ mm$^2$K/W and with the stack cooled from both faces.
With the PHY at $2$ W or with $1$ W in each core die the top interfaces come first, since the strip then carries less of the heat.
For another probe the product can change its sign, and a better bond below the hottest core die heats that die by $0.065$ K.
We could not access the results of \cite{LSY26}, so we cannot compare the two orders.

\subsection{Strong products}\label{S-sec:strong}

\begin{figure*}[!t]
\centering
\includegraphics[width=0.86\textwidth]{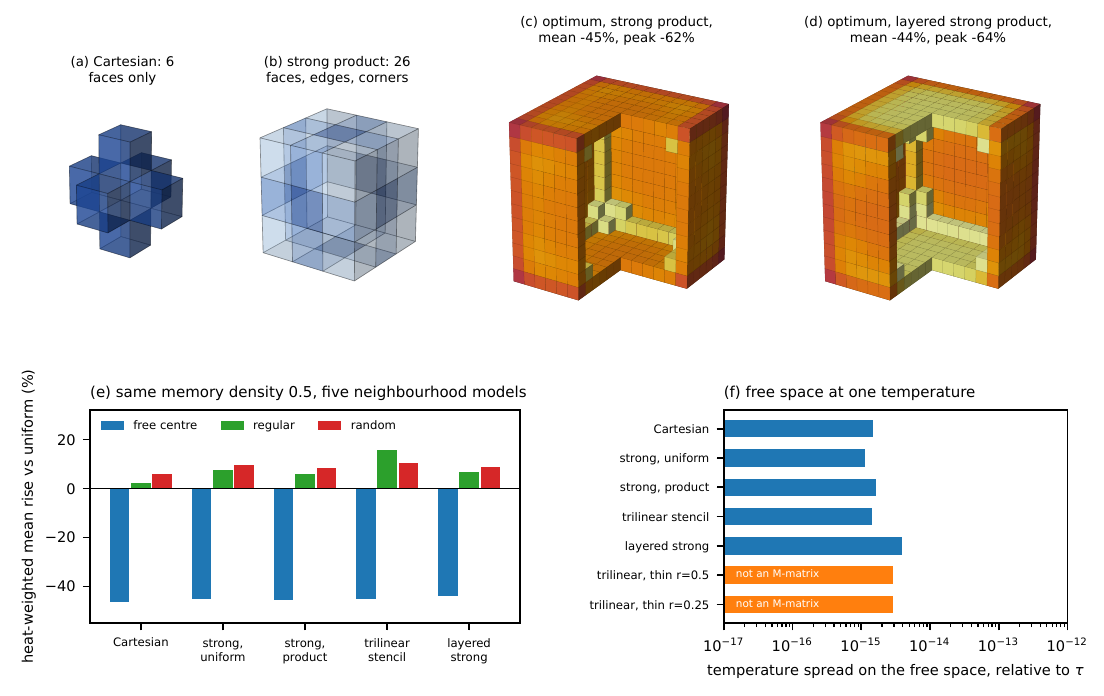}
\caption{Central free space on weighted strong products. (a), (b) The six neighbours of the grid and the $26$ neighbours of the strong product. (c), (d) Optimal layouts at half density with all neighbours and with a weak vertical coupling. (e) Heat-weighted mean rise of the central free space, a regular checkerboard and a random layout against a uniform layout, for five models of the neighbourhood. (f) Spread of the temperature on the free space, relative to the threshold $\tau$, with two models of thin trilinear elements that are not M-matrices.}\label{S-fig:strong}
\end{figure*}

A model in three dimensions may join each cell to all its $26$ neighbours, through faces, edges and corners, as the weighted strong product of the paths does \cite[Proposition~30]{KanA}.
Theorem~\ref{thm:free} needs only nonnegative conductances, so it holds there too.
We repeated the cube of Figure~\ref{fig:free} with all $26$ neighbours and the same bulk conductivity, each boundary cell joined to every coolant cell among its neighbours.
Rounded to whole cells, the central free space lowers the mean rise by $46.6$ percent with faces only, by $45.3$ percent with equal weights of all neighbours and by $45.3$ percent with the stencil of trilinear elements on cubes.
It lowers the peak by $63.5$, $62.2$ and $62.0$ percent.
About half of the cells lie at the threshold, and the rounding of Figure~\ref{fig:free} gives $64$ percent for the first case.
Regular layouts lose more on the strong product, $7.6$ against $2.1$ percent, since diagonal contacts join hot memory cells.
In every model the free cells lie at the threshold temperature within $5\cdot 10^{-15}$ relative, and none touches the coolant, as Figure~\ref{S-fig:strong} shows.
A corner cell meets $19$ coolant cells in these models and $3$ with faces only, so the models cool edges and corners differently, and we compare layouts only within each model.
Trilinear elements on a brick that is not a cube have positive entries off the diagonal \cite[Section~VII]{KanA}, so the proof does not apply to thin dies, although the checks still held.

\subsection{Arrangements}\label{S-sec:arrangements}

The model of the via arrays of imec has $70\times 70\times 14$ cells on a square of $5$ mm, with cells of $5\,\mu$m within $85\,\mu$m of the centre of the heater.
The bond is the polymer at $0.29$ W/(m\,K) over a stand-off of $0.7$ to $1\,\mu$m, which gives $2.41$ to $3.45$ mm$^2$K/W.
Each cell of the bond that holds a via mixes it with a copper pad of $0.05$ to $0.5$ mm$^2$K/W in proportion to the area of the pad.
The diode is a cell of $10\,\mu$m at the centre of the heater, and Table~\ref{S-tab:inputs} gives the other inputs.

The four tiers stand on the wafer of $725\,\mu$m, and each has a bond of $3.45$ mm$^2$K/W, a die of $25\,\mu$m and a back end of line of $1.5\,\mu$m at $1.4$ W/(m\,K).
The square of $2$ mm has insulated sides and cells of $40\,\mu$m, and the chuck film is $3\cdot 10^4$ W/(m$^2$K).
Islands of $160\,\mu$m at a pitch of $400\,\mu$m carry either Cu-Cu bonds over $12$ percent of their area, which gives $1.17$ mm$^2$K/W, or a channel of $10^5$ W/(m$^2$K) under the die.
Every floor has the same number of islands.
Islands that leave the square come back at the opposite side, so every arrangement keeps the area of the islands.
Table~\ref{S-tab:tiers} gives the results.

\begin{table}[!t]
\centering
\footnotesize
\caption{Four tiers with islands at a pitch of $400\,\mu$m, in percent against the aligned arrangement. Peak and mean refer to the top die under $1$ W spread over the four dies. Spot refers to a heater of $200\,\mu$m on the top die at $16$ positions. Margin is the factor by which a leakage conductance of $1$ W/(K\,cm$^3$) in the dies can grow before thermal runaway.}\label{S-tab:tiers}
\begin{tabular}{llccccc}
\toprule
Kind & Layout & Peak & Mean & Spot & Worst & Margin\\
\midrule
Links & staggered & $+0.3$ & $+0.4$ & $+0.3$ & $+0.3$ & $-0.3$\\
Links & golden & $+0.4$ & $+0.3$ & $+0.0$ & $+0.1$ & $-0.3$\\
Links & random & $+1.1$ & $+0.3$ & $+0.5$ & $+1.1$ & $-0.2$\\
Sinks & staggered & $-2.6$ & $-1.2$ & $-0.1$ & $-0.1$ & $+1.3$\\
Sinks & golden & $+0.3$ & $-1.5$ & $-0.2$ & $+1.0$ & $+1.5$\\
Sinks & random & $+21.9$ & $+1.0$ & $+0.7$ & $+2.7$ & $-1.4$\\
\bottomrule
\end{tabular}
\end{table}

The floors of an arrangement carry the same square lattice of islands at the pitch $p$, shifted from floor to floor, and islands that leave the square come back at the opposite side.
Aligned floors have no shift, and staggered floors shift every second floor by $\displaystyle\frac{p}{2}$ in both directions.
The golden shift moves the lattice of the floor $q=0,1,\dots$ by $p\left(\{q\phi\},\{q\phi^2\}\right)$, where $\{x\}$ is the fractional part of $x$ and $\phi$ the golden ratio.
Since $\phi^2=\phi+1$, the two components agree, so the golden shift runs along the diagonal of the cell.
The silver shift $p\left(\{q\theta\},\{q\theta^2\}\right)$ with $\theta=1+\sqrt 2$ runs along a line of slope $2$, since $\theta^2=2\theta+1$.
The sunflower places the via $k$ at a radius proportional to $\sqrt k$ and at the angle $\displaystyle\frac{2\pi k}{\phi^2}$ \cite{Vog79}, and random floors draw islands that do not overlap.

By the three-distance theorem the first $N$ values of $\{q\phi\}$ split the unit interval into gaps of at most three lengths, and into two lengths in the ratio $\phi$ when $N$ is a Fibonacci number \cite{Swi58}.
As for every irrational step, each new floor falls into one of the widest gaps, and the sequence has the smallest order of discrepancy, $\displaystyle\frac{\log N}{N}$, which every irrational with bounded partial quotients attains, the golden ratio having all of them equal to one \cite{Nie92}.
It is still a sequence on one line.
Table~\ref{S-tab:golden} compares it with shifts that spread in two dimensions.
These are the plastic-number shift $\displaystyle p\left(\left\{\frac{q}{g}\right\},\left\{\frac{q}{g^2}\right\}\right)$ with $g^3=g+1$, the Fibonacci lattice $\displaystyle p\left(\frac{k}{F_m},\left\{\frac{kF_{m-1}}{F_m}\right\}\right)$ and the quadrant shifts $(0,0)$, $\displaystyle\left(\frac{p}{2},\frac{p}{2}\right)$, $\displaystyle\left(\frac{p}{2},0\right)$ and $\displaystyle\left(0,\frac{p}{2}\right)$.
It also gives the shifts of three floors that the method of Nelder and Mead finds for the heat-weighted rise of sinks.
With four floors at $p=8\ell$ the golden shift lowers the heat-weighted rise of sinks by $9.0$ percent below aligned sinks. The shifts that spread in two dimensions do less, $8.6$ percent for the plastic-number shift, $8.5$ percent for the quadrant and $7.5$ percent for the Fibonacci lattice, although the islands of the last two do not overlap in projection. A direct search by the method of Nelder and Mead, started from the golden shift, reaches $9.2$ percent with shifts close to the golden ones, and the smeared bound lies $15.3$ percent below. For the peak the quadrant and the staggered floors do better, with $-13.3$ and $-12.8$ against $-6.4$ percent. With eight floors the best of these shifts is the plastic-number shift, $-12.5$ percent against $-12.2$ percent for the golden shift, and at $p=4\ell$ with four floors it is the golden shift, $-1.9$ percent. The golden shift is thus close to the best shifts for the total heating, but not for the peak.

\begin{table}[!t]
\centering
\scriptsize
\setlength{\tabcolsep}{3pt}
\caption{Shifts of the floors for sinks under uniform heat, in percent against aligned floors. The first three columns have four floors, the last eight floors.}\label{S-tab:golden}
\begin{tabular}{lcccc}
\toprule
Shift & mean, $4\ell$ & mean, $8\ell$ & peak, $8\ell$ & mean, $8\ell$, $8$ floors\\
\midrule
staggered & $-1.6$ & $-7.7$ & $-12.8$ & $-10.8$ \\
golden shift & $-1.9$ & $-9.0$ & $-6.4$ & $-12.2$ \\
silver shift & $-1.4$ & $-8.0$ & $+3.3$ &  \\
plastic-number shift & $-1.5$ & $-8.6$ & $-4.3$ & $-12.5$ \\
Fibonacci lattice & $-1.2$ & $-7.5$ & $-2.8$ & $-10.7$ \\
quadrant & $-1.6$ & $-8.5$ & $-13.3$ & $-12.0$ \\
optimized &  & $-9.2$ & $-3.9$ &  \\
smeared bound & $-5.1$ & $-15.3$ & $-24.8$ & $-19.2$ \\
\bottomrule
\end{tabular}
\end{table}

For the sweep of the pitch the lateral geometry scales with $p$, on a square of $5p$ with $25$ islands of $0.4p$ per floor and cells of $p/10$, while the layers stay the same.
Figure~\ref{S-fig:density}(a) and (b) give the heat-weighted rise under uniform heat against the aligned arrangement, and Section~\ref{sec:arrangements} quotes its range.
The smeared layout spreads the same conductance evenly, and by convexity it is a lower bound for every arrangement under a load that is uniform across the floors.

\begin{figure*}[!t]
\centering
\includegraphics[width=\textwidth]{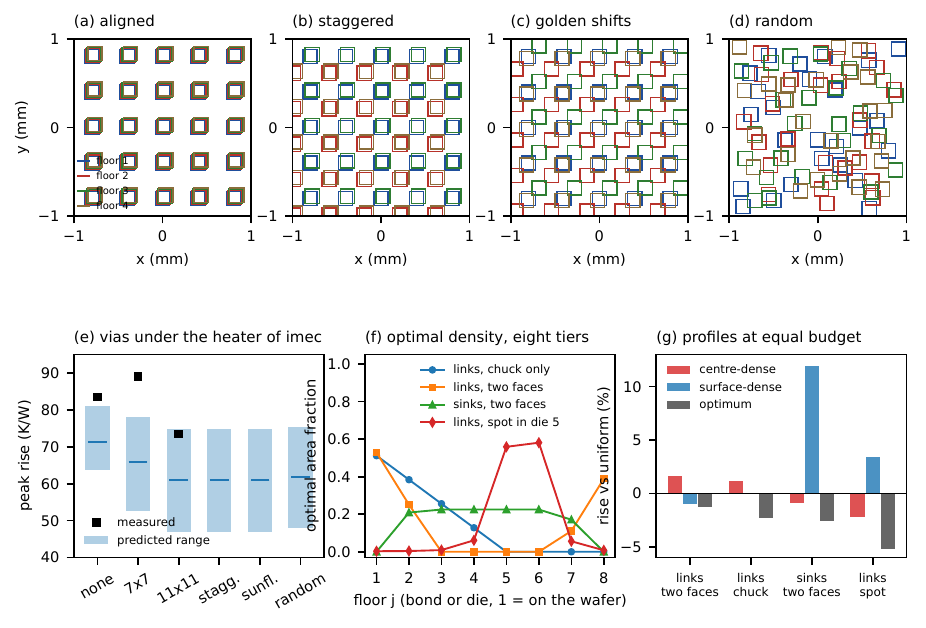}
\caption{Arrangements and density of links and sinks. (a) to (d) Islands of four floors on a square of $2$ mm, aligned, staggered, with the golden shift of Section~\ref{S-sec:arrangements}, and random. (e) Peaks under the heater of imec with no vias, $7\times 7$ and $11\times 11$ vias and three rearrangements of the dense array. The bars are the predicted ranges, the dashes the middle inputs and the squares the measured values \cite{OCV11}. (f) Optimal area fractions of islands in the eight-tier stack, for links with the chuck alone and with a heat sink on top, for sinks with both, and for links with a spot in the die $5$. (g) Heat-weighted rise of three profiles against a uniform layout of the same budget.}\label{S-fig:arrangements}
\end{figure*}

The eight tiers stand on the same wafer, on a square of $2$ mm with cells of $80\,\mu$m.
Every die carries the same heat, and the budget is the area fraction $f_j$ of islands per floor with the mean $0.16$ and $f_j\leq 1$.
Without a lateral grading the stack is a path of layers, and sequential quadratic programming on this path gives the optimum, which the full model reproduces within rounding.
For the spots the optimality criteria iteration of Theorem~\ref{thm:density}(ii) runs on the full model.
Table~\ref{S-tab:density} compares fixed profiles with the optimum, and Figure~\ref{S-fig:arrangements} shows the layouts and the optimal fractions.
Islands of $160\,\mu$m on sites at a pitch of $200\,\mu$m realize each profile with $200$ islands in all.
Table~\ref{S-tab:opt8} gives the optimal fractions.

\begin{table}[!t]
\centering
\scriptsize
\setlength{\tabcolsep}{2.6pt}
\caption{Optimal area fractions of islands per floor in the eight-tier stack, from the wafer up. Links lie in the bonds and sinks under the dies. The spot is a square of $200\,\mu$m at the centre of the die $5$ or of the top die.}\label{S-tab:opt8}
\begin{tabular}{lcccccccc}
\toprule
Case & $1$ & $2$ & $3$ & $4$ & $5$ & $6$ & $7$ & $8$\\
\midrule
Links, chuck & $0.51$ & $0.38$ & $0.26$ & $0.13$ & $0.00$ & $0.00$ & $0.00$ & $0.00$\\
Links, two faces & $0.53$ & $0.25$ & $0.00$ & $0.00$ & $0.00$ & $0.00$ & $0.11$ & $0.39$\\
Sinks, chuck & $0.00$ & $0.14$ & $0.19$ & $0.19$ & $0.19$ & $0.19$ & $0.19$ & $0.19$\\
Sinks, two faces & $0.00$ & $0.21$ & $0.23$ & $0.23$ & $0.23$ & $0.23$ & $0.17$ & $0.00$\\
Links, spot, die 5 & $0.00$ & $0.00$ & $0.01$ & $0.06$ & $0.56$ & $0.58$ & $0.06$ & $0.01$\\
Sinks, spot, die 5 & $0.00$ & $0.00$ & $0.01$ & $0.11$ & $1.00$ & $0.13$ & $0.02$ & $0.01$\\
Links, spot on top & $0.02$ & $0.02$ & $0.02$ & $0.02$ & $0.03$ & $0.07$ & $0.23$ & $0.87$\\
\bottomrule
\end{tabular}
\end{table}

\begin{table}[!t]
\centering
\footnotesize
\caption{Heat-weighted rise of the eight-tier stack against a uniform layout of the same budget, in percent. Centre-dense and surface-dense profiles change quadratically with the distance from the middle floor, and the profile toward the chuck falls quadratically from the wafer.}\label{S-tab:density}
\begin{tabular}{lcccc}
\toprule
Case & centre & surface & chuck & optimum\\
\midrule
Links, two faces & $+1.6$ & $-1.0$ & $-0.3$ & $-1.3$\\
Links, chuck & $+1.2$ & $+0.0$ & $-2.0$ & $-2.3$\\
Sinks, two faces & $-0.9$ & $+11.9$ & $+13.1$ & $-2.5$\\
Sinks, chuck & $+3.9$ & $+9.1$ & $+34.2$ & $-2.4$\\
Links, spot & $-2.2$ & $+3.4$ & $+2.9$ & $-5.2$\\
Sinks, spot & $-6.0$ & $+6.0$ & $+4.0$ & $-15.5$\\
\bottomrule
\end{tabular}
\end{table}

\subsection{Central free space}\label{S-sec:freecheck}

The cube of Figure~\ref{fig:free} has $12^3$ cells of unit conductance, a film of conductance $h$ on every face of a boundary cell and the capacity $1$ in every cell.
Accelerated projected gradients on the layouts of the power $Q$ give the fractional optimum of Theorem~\ref{thm:free}, and rounding keeps the cells with the largest share.
The onion layout fills the cells by their distance from the nearest cooled face and comes within $1.5$ percent of the rounded optimum at half density.
The stack has a base die of $60\,\mu$m and sixteen slots, each a bond of $4.2$ mm$^2$K/W and a core die of $30\,\mu$m, on a footprint of $11$ mm by $11$ mm. An interface of $0.2$ mm at $9.71$ W/(m\,K) and a copper lid of $3$ mm lie on top.
The lid has a film of $10^4$ W/(m$^2$K), and the base die one of $10^4$ W/(m$^2$K) for two cooled faces or $10^3$ W/(m$^2$K) under a lid.
Twelve slots carry $0.5$ W each, and we evaluated all $1820$ choices of the four free slots.

The free-space results rest on models that are symmetric at the scale of the cells.
In a package the cells of one die share its silicon, the dies differ in thickness and joints, the lid cools one face and the base die heats the other.
The grounding of a memory cell is therefore asymmetric and depends on its place in the stack.
Theorem~\ref{thm:free} still applies to such a network, but its optimum and its gain depend on this asymmetry, which our macro models do not resolve.
The free centre also raises obstacles that we did not study.
A hollow shell needs mechanical support, signals, power and through-silicon vias must be routed around the free space, dummy silicon or spacers that fill it cost area and yield, and a channel that cools it must be fabricated and supplied.

\section{Details of the comparisons with measurements}\label{S-sec:measuredextra}

\begin{enumerate}
\item Bonded wafer pairs of imec. Oprins et al.\ measured a heater of $100\,\mu$m by $100\,\mu$m in the top wafer of a pair bonded face to face and the aligned heater in the bottom wafer \cite{OCH16,OCW20}.
We predict the difference of their rises per watt with the layer thicknesses of these papers.
The other inputs are silicon at $130$ to $150$ W/(m\,K), oxide at $1.0$ to $1.4$ W/(m\,K), SiCN at $1$ to $2$ W/(m\,K) and a chuck film of $10^4$ to $10^5$ W/(m$^2$K).
We add no resistance at the bonded interface itself, since the papers give it only as a fit.
For the bond of $1.3\,\mu$m the theory gives $30$ to $43$ K/W under $50\,\mu$m of top silicon and $47$ to $67$ K/W under $5\,\mu$m, against the measured $38.5\pm 1.8$ and $49.2\pm 4.2$ K/W.
For the bond of $550$ nm under $5\,\mu$m it gives $25$ to $34$ K/W against $28.3$ K/W.
Each measurement lies inside its predicted range.
With the same inputs, however, the ratio of the two values for the bond of $1.3\,\mu$m is $1.53$ to $1.61$ against the measured $1.28$.
The theory thus overstates this ratio by $20$ to $26$ percent.
It predicts a drop of $35$ to $38$ percent from the thicker top silicon, against the measured $22$ percent.
The two test chips differ in more than their top silicon, so this error may lie in the inputs.
The ratio between the bonds of $550$ nm and $1.3\,\mu$m is $0.47$ to $0.55$ against $0.58$, which fits a resistance of the interface that does not scale with the thickness of the bond.
\item A hot spot in a thinned die of imec. In a die of $25\,\mu$m bonded with Cu--Cu bonds and polymer to a wafer of $725\,\mu$m, diodes under a heater measured $82$ and $125$ K/W for heaters of $100$ and $50\,\mu$m \cite{OCT10,OCT11}.
On a single die of $725\,\mu$m the same heaters gave about $34$ and $60$ K/W.
For the single die there is no bond, and with silicon at $140$ to $150$ W/(m\,K) the theory predicts $37.8$ to $43.8$ and $74.7$ to $83.4$ K/W, too high by $11$ to $29$ and $25$ to $39$ percent.
With the film of $5\cdot 10^4$ W/(m$^2$K) these values lie within $1$ percent of the classical solution for a square source on a half space, which is $37.4$ to $40.1$ and $74.8$ to $80.2$ K/W.
The film of $10^4$ W/(m$^2$K) adds about $3.4$ K/W.
Even the classical values lie $10$ to $34$ percent above the measured ones, so the error lies in the inputs or in reading the figure.
For the thinned die the bond lies between a copper bound of $0.5$ and a polymer bound of $3.4$ mm$^2$K/W.
The theory then predicts $48.9$ to $78.8$ and $89.4$ to $124.9$ K/W.
The measured $82$ K/W lies $4$ percent above the first range, and the measured $125$ K/W at the top of the second.
The ratio of the thinned to the single die cancels part of the error of the inputs.
With the same silicon and the same film for both dies it is $1.26$ to $1.89$ and $1.18$ to $1.53$, against the measured $2.41$ and $2.08$.
The theory thus underestimates the effect of thinning and bonding by at least $21$ and $26$ percent.
The profile is that of the heater of $100\,\mu$m, along an axis through its centre. Normalized by the peak, the predicted rise at $0$, $60$, $83$, $118$ and $165\,\mu$m is $1$, $0.64$, $0.48$, $0.34$ and $0.22$ for the polymer bound.
The measured values are $1$, $0.68$, $0.48$, $0.34$ and $0.21$. We read a diode of $10\,\mu$m at the centre of the heater. If the diodes average over the heater instead, the theory gives $31.9$ to $37.5$ and $63.2$ to $71.0$ K/W for the single die,  which is $-6$ to $+10$ and $+5$ to $+18$ percent from the measured values. For the thinned die it gives only $41.1$ to $68.3$ and $76.6$ to $110.2$ K/W, so the shortfall grows. The ratio of the two dies hardly depends on the reading, with $1.25$ to $1.93$ and $1.19$ to $1.60$.
\item Vias under a hot spot of imec. On the same die, arrays of $7\times 7$ and $11\times 11$ vias of $5\,\mu$m with Cu-Cu pads lie under the heater of $100\,\mu$m \cite{OCV11}. With the polymer bond of $2.41$ to $3.45$ mm$^2$K/W and the inputs of Table~\ref{S-tab:inputs}, Section~\ref{sec:arrangements} gives the predictions. The authors read the stand-off and the adhesive from sections after the test and updated their model until the cases with vias agreed, so their agreement is not a prediction \cite{OCV11}.
\item  Additivity, a consistency check. In the uniform mode of a layered product the resistance of a bonding layer does not depend on which chip below it is powered, since the whole power crosses the layer either way.
Colgan et al.\ measured this ratio in four-high stacks \cite{CAD12}.
It was $1.01$ at $50\,\mu$m pitch and $0.98$ at $71\,\mu$m, always between $0.95$ and $1.04$.
At $100\,\mu$m pitch it fell to $0.89$ and $0.76$, in regions next to regions of lower resistance.
There the layer is not uniform, so this error belongs to the theory and shows where its assumption fails.
Layers of the same pitch at different heights differed by $6$ to $16$ percent, which sets the scale of the change from layer to layer.
\item  Signs, a consistency check.  Added conductance lowers every driving-point resistance and every real driving-point impedance, by \cite[Proposition~6]{KanA}. It gives no sign for temperatures read away from the heat.
Hybrid bonds and thinner joints with more bumps add conductance, and every measured change of a thermal resistance in \cite{KLK22}, \cite{KLK23}, \cite{KLJ23} and \cite{PNH26} has this sign.
\item Bonding layers. Imec measured hybrid bonds made wafer to wafer at $0.80$ to $1.28$ mm$^2$K/W, falling with the copper density, and dielectric bonds at $0.225$ to $0.47$ mm$^2$K/W \cite{OCW20,CVL20}.
Their reference for microbumps with underfill at $40\,\mu$m pitch and $13\,\mu$m standoff is $4.2$ mm$^2$K/W.
In four-high stacks at IBM, microbumps with underfill gave $8.0$, $15.5$ and $19.0$ mm$^2$K/W at the pitches $50$, $71$ and $100\,\mu$m \cite{CAD12}.
The values of imec are for the bonded layer alone, extracted with the authors' own model, and those of IBM are net of about $5.5$ mm$^2$K/W for the silicon and dielectrics of a chip.
The bonding layer of Section~\ref{sec:application} has $3.6$ mm$^2$K/W, which is $14$ percent below the value of imec. The predictions for hybrid bonds use the microbump value $4.2$ mm$^2$K/W of imec, and  so does the prediction per die, while the share of the joints uses $3.6$.
This is an input of the model, and it does not test the theory.
\item Hybrid bonds. We predict this change with the interfaces of imec, microbumps of $4.2$ and hybrid bonds of $0.80$ to $1.28$ mm$^2$K/W, and no fitted parameter, for the layers of Section~\ref{sec:application} as a layered product.
The internal resistance of $8$ to $16$ dies then falls by $44$ to $52$ percent when microbumps give way to hybrid bonds.
The predicted total resistance to the coolant falls by $20$ to $33$ percent.
Samsung measured internal reductions of $12$ to $13$ percent on twelve-high test vehicles in servers \cite{PNH26} and reductions of the stack resistance by $13$ to $28$ percent \cite{KLK23}.
For twelve dies the predicted internal reduction is $44.6$ to $51.9$ percent, too high by a factor of $3.5$ to $4.3$.
The predicted drop of the total resistance overlaps the measured drop of the stack resistance, whose definition may differ from ours.
Joints in products may differ from the interfaces of test vehicles, the papers may define the internal resistance differently, and the base die, the interface material, the vias, dummy bumps and the underfill dilute the gain.
These data do not separate these causes, nor the error of the inputs from that of the theory. Like the rows per die and for the share of the joints, these rows test the input joint resistances rather than the theory.
SK hynix reported a resistance $22.8$ percent below that of microbumps with molded underfill at equal bump density, for eight dies, without stating whether it was measured \cite{KLJ23}.
\item Joint share. In the model of Section~\ref{sec:application} the joints carry $60$ percent of the internal resistance of eight dies.
Samsung measured, by the method of ASTM D5470, a stack resistance of $0.60$ times the reference for joints $30$ percent thinner with twice the bumps \cite{KLK22}.
If the joint resistance falls by the factor $f$, the joints must carry the share $\displaystyle\frac{0.4}{1-f}$ of the stack resistance.
This share is at least $40$ percent for any $f$ and $62$ percent for $f=0.35$, the value when the bumps carry the heat, and the prediction lies in this range.
\item Number of dies. With the microbumps of imec and the back end of line of Section~\ref{sec:application}, each added die adds $0.069$ K/W for the size of about $90$ mm$^2$ that SK hynix state \cite{SOH16}.
They measured $1.31$ and $2.08$ K/W for four and eight core dies of the same total height, so each added die adds $0.19$ K/W.
The prediction is too low by a factor of $2.8$.
The joints of this test vehicle are not stated and its size is ambiguous, so the error mixes the two kinds.
With the same total height the added joints displace silicon, which changes the prediction by about $2$ percent.
Two points cannot test whether the growth is affine.
\item Three chips. Matsumoto et al.\ stacked three chips of $9$ mm by $9$ mm with $80\,\mu$m of silicon, joined by interconnect layers of $24.7\,\mu$m without underfill and cooled from below \cite{MIS11,MIS12}.
Heaters in the top chip gave $3$ W spread over $16$ heaters, or $2$ W in one spot heater of $0.6$ mm by $0.5$ mm.
We model the stack as a layered product with $n=2$, with the cosine modes of the chip as lateral modes, which is the continuum form of Proposition~\ref{prop:product}(ii).
The papers do not give the conductivity of the interconnect layer as a uniform layer, so we calibrate it on the spread load only, which gives $1.0$ W/(m\,K).
Matsumoto et al.\ extracted $1.6$ W/(m\,K) for these layers with their own finite element model, and we do not know which of its features account for the difference  between $1.0$ and $1.6$ W/(m\,K).
The ratio of the middle to the top rise under this load hardly depends on that value, and the theory gives $0.58$ to $0.62$ for conductivities from $0.6$ to $1.6$ W/(m\,K), against the measured $0.57$.
This ratio comes from the data that fix the conductivity, so it checks the form of the model but is not a prediction, and the measured value lies just outside the range.
For the spot the theory then predicts $3.9$ to $5.6$ K for the middle chip and $10.9$ to $20.6$ K for the top chip, against the measured $4.4$ and $24.0$ K.
The ranges cover the unknown distance of $0.05$ to $0.3$ mm between the spot heater and its sensor.
On a stack of two chips with through-silicon vias we take the conductivities of $185$ and $120$ W/(m\,K) that Matsumoto et al.\ extracted for these chips, and we calibrate the interconnect on its own spread load.
The theory then predicts $5.7$ to $8.6$ K for the spot against the measured $20.8$ K.
\item Outside the theory. The hardware has no joints under its heaters and sensors, which a laterally uniform layer cannot represent.
 Such an area removes conductance next to the spot, which raises the driving-point resistance of the spot by \cite[Proposition~6]{KanA}. The readings of a sensor beside the spot are transfer quantities, so this suggests the sign of the errors above but does not prove it.
We do not fit its size. We have not tested whether such areas account for the difference between our $1.0$ and the $1.6$ W/(m\,K) of Matsumoto et al.
The film of the authors' model is $5000$ W/(m$^2$K).
With it, the emulated measurement from the sensor next to the spot, with $0.1$ percent noise and the fit of Section~\ref{sec:practice}, gives a capacitance of $2.8\cdot 10^{-4}$ J/K up to $8.3$ K/W and diverges at $14.4$ K/W.
Matsumoto et al.\ measured about $2\cdot 10^{-4}$ J/K up to $9.4$ K/W and the divergence near $15.8$ to $16$ K/W \cite{MIS12}. The sensor is a ring of width $0.1$ mm at a radius of $0.45$ mm in the top chip, and the spot is a disc of the same area. At $9.85$ and $13.5$ K/W the emulated curve has $2.7$ and $10$ times the measured capacitance, so the layered product misses the structure between the plateau and the divergence.
\item Not found. Measured temperatures against the number of dies of memory products, measured temperatures of each core die and structure functions of memory stacks that resolve their dies were not found in our search.
\end{enumerate}

\begin{table*}[!t]
\centering
\footnotesize
\caption{Inputs of the comparisons with measurements. Conductivities are in W/(m\,K), film coefficients in W/(m$^2$K) and interface resistances $R''$ in mm$^2$K/W.}\label{S-tab:inputs}
\begin{tabular}{p{2.5cm}p{5.2cm}p{3.7cm}p{4.6cm}}
\toprule
Case & Layers from the bottom & Boundaries and modes & Heaters, readings and ranges\\
\midrule
Bonded wafer pairs of imec \cite{OCH16,OCW20} & silicon $750\,\mu$m, oxide $825$ nm, or $850$ nm for the bond of $550$ nm, the bond, oxide, top silicon $50$ or $5\,\mu$m. Bond $R''=1.0/k_{\mathrm{ox}}+0.24/k_{\mathrm{SiCN}}$ for $1.3\,\mu$m and $0.55/k_{\mathrm{ox}}$ for $550$ nm & chuck film $10^4$ to $10^5$ below and $10$ above, square of $4$ mm, $1300$ cosine modes in each direction & heaters of $100\,\mu$m on both sides of the bond, each read as its mean, top minus bottom per watt. Silicon $130$ to $150$, oxide $1.0$ to $1.4$, SiCN $1$ to $2$\\
Hot spot of imec \cite{OCT10,OCT11} & silicon $725\,\mu$m, bond of $0.85\,\mu$m with $R''=0.5$ to $3.4$, silicon $25\,\mu$m and a back end of line of $1.5\,\mu$m at $1.4$. The single die has no bond and no thin silicon & chuck film $10^4$ to $5\cdot 10^4$ below and $10$ above, square of $5$ mm, $1200$ modes in each direction & heaters of $100$ and $50\,\mu$m on top, diodes of $10\,\mu$m at the top face of the silicon at $0$ to $165\,\mu$m along an axis, or the mean over the heater. Silicon $140$ to $150$\\
Vias of imec \cite{OCV11} & silicon $725\,\mu$m, polymer bond $R''=2.41$ to $3.45$ with Cu-Cu pads of $0.05$ to $0.5$ at the vias, silicon $25\,\mu$m and a back end of line of $1.5\,\mu$m at $1.4$ & chuck film $10^4$ to $10^5$ below and $10$ above, square of $5$ mm, $68600$ cells & heater of $100\,\mu$m, diode of $10\,\mu$m at its centre, vias of $5\,\mu$m at the pitches $20$ and $13\,\mu$m. Silicon $130$ to $150$\\
Layer ratio of IBM \cite{CAD12} & the uniform mode of a layered product & none & the resistance of a layer does not depend on the layers below, an identity\\
Stacks of ASET \cite{MIS11,MIS12} & three or two chips of silicon $80\,\mu$m with interconnect layers of $24.7\,\mu$m at $k_{\mathrm{int}}=1.0$ from the spread load. Silicon $148$, or $185$ and $120$ for the two chips & film $5000$ below, adiabatic above, square of $9$ mm, $120$ modes in each direction & spot of $0.6$ mm by $0.5$ mm with $2$ W, sensor at a gap of $0.05$ to $0.3$ mm. For the spread load $16$ heaters with $3$ W\\
Structure function of ASET \cite{MIS12} & the two-chip stack in an axisymmetric model, the spot as a disc of the same area & film $5000$ below & ring of width $0.1$ mm at a radius of $0.45$ mm in the top chip, $400$ samples from $1\,\mu$s to $100$ s, noise of $0.1$ percent\\
Hybrid bonds \cite{PNH26,KLK23} & the stack of Section~\ref{sec:application} with a base die of $120\,\mu$m and $N$ slabs, interface material of $0.2$ mm and a lid of $3$ mm & as in Section~\ref{sec:application} & heat over the full area, a one-dimensional series. Microbumps $4.2$ and hybrid bonds $0.80$ to $1.28$\\
Per die and share of the joints \cite{SOH16,KLK22} & the stack of Section~\ref{sec:application} & as in Section~\ref{sec:application} &  bonding layer $4.2$ per die on about $90$ mm$^2$ and $3.6$ for the share, a one-dimensional series\\
\bottomrule
\end{tabular}
\end{table*}

\section{Reproducibility}\label{S-sec:repro}

The computations use Python 3.14.4 with NumPy 2.5.5, SciPy 1.18.1 and Matplotlib 3.11.2 on one core of a laptop.
Every model is built from the inputs stated in this supplement, and the scripts fix the seeds of random layouts and of noise.
Table~\ref{S-tab:repro} lists the scripts behind every figure and table and the data that they write.
The scripts are available from the author on request.

\begin{table*}[!t]
\centering
\footnotesize
\caption{Scripts and data of the figures and tables. A script that makes a figure reads the data that the scripts before it write, in the folder \texttt{out}.}\label{S-tab:repro}
\begin{tabular}{>{\raggedright\arraybackslash}p{3.6cm}>{\raggedright\arraybackslash}p{8.0cm}>{\raggedright\arraybackslash}p{5.0cm}}
\toprule
Item & Scripts & Data\\
\midrule
Figure~\ref{fig:hbm}, Table~\ref{S-tab:net} & \texttt{make\_fig\_hbm\_network.py} with \texttt{aligned\_model.py} and \texttt{cellheat.py} & none\\
Figure~\ref{S-fig:practice} & \texttt{junction\_sink\_prediction.py}, \texttt{make\_fig\_junction\_prediction.py} & none\\
Table~\ref{tab:et} & \texttt{electrothermal\_extras.py}, \texttt{imec\_diode\_reading.py}, \texttt{run\_imec\_tsv.py} & \texttt{electrothermal\_extras.json}, \texttt{imec\_diode\_reading.json}, \texttt{imec\_tsv.json}\\
Figure~\ref{S-fig:product} & \texttt{product\_form.py}, \texttt{make\_fig\_product\_form\_rev8.py} & \texttt{product\_form\_*.json}\\
Section~\ref{S-sec:bondextra} & \texttt{bond\_placement.py}, \texttt{bond\_robustness.py} & \texttt{bond\_placement\_*.json}, \texttt{bond\_robustness.json}\\
Figure~\ref{fig:free} & \texttt{run\_central\_free.py}, \texttt{make\_fig\_central\_free.py} & \texttt{central\_free.json}\\
Figures~\ref{S-fig:density} and~\ref{S-fig:arrangements}, Tables~\ref{S-tab:tiers}, \ref{S-tab:golden}, \ref{S-tab:opt8} and~\ref{S-tab:density} & \texttt{sinkstack.py}, \texttt{run\_imec\_tsv.py}, \texttt{run\_tier\_arrangements.py}, \texttt{run\_density\_stack.py}, \texttt{run\_arrangement\_sweep.py}, \texttt{run\_golden\_shift.py}, \texttt{check\_density\_theorem.py}, \texttt{check\_random\_heat.py}, \texttt{make\_fig\_density\_B.py} & \texttt{imec\_tsv.json}, \texttt{tier\_arrangements.json}, \texttt{density\_stack.json}, \texttt{arrangement\_sweep.json}, \texttt{golden\_shift.json}, \texttt{density\_theorem\_checks.json}, \texttt{random\_heat\_checks.json}\\
Figure~\ref{S-fig:strong} & \texttt{run\_strong\_product.py}, \texttt{make\_fig\_strong\_product.py} & \texttt{strong\_product.json}\\
Figure~\ref{fig:hw}, Tables~\ref{tab:hw} and~\ref{S-tab:inputs} & \texttt{hardware\_compare.py}, \texttt{hardware\_fit.py}, \texttt{hardware\_aset.py}, \texttt{hardware\_aset\_sf.py}, \texttt{hardware\_sf\_resolution.py}, \texttt{imec\_diode\_reading.py}, \texttt{make\_fig\_paperB.py} & \texttt{hw\_*.json}, \texttt{imec\_*.json}\\
\bottomrule
\end{tabular}
\end{table*}

\section{Open questions}

We list the questions that remain open.
\begin{enumerate}

\item Proposition~\ref{S-prop:periodic} is proved for layered products. For the stack with molding compound above the strip the second differences decay like $\mu_1^N$, not like $\mu_1^{2N}$. We have no proof of the form of this decay for periodic stacks that are not layered products.

\item Theorem~\ref{thm:centre} needs a load that is uniform along the axis. For loads that vary along it, such as the dies of a stack with a hot spot, we do not know which profiles are optimal beyond Theorem~\ref{thm:density}(ii).
\item For the peak rise the best profile can favour the centre, as Proposition~\ref{S-prop:radial} shows in three dimensions. We have no rule for the peak in layered products.
\end{enumerate}

\end{document}